\documentclass[reqno,12pt]{amsart}

\usepackage[T1]{fontenc}
\usepackage[utf8]{inputenc}
\usepackage{lmodern}
\usepackage{mathrsfs,amsmath,amssymb,amsthm,mathtools}
\usepackage{graphicx,booktabs,array,microtype}
\usepackage[a4paper,margin=1in]{geometry}
\usepackage[colorlinks=true,linkcolor=blue,citecolor=blue,urlcolor=blue]{hyperref}

\mathtoolsset{showonlyrefs}

\allowdisplaybreaks
\theoremstyle{plain}
\newtheorem{theorem}{Theorem}[section]
\newtheorem{proposition}[theorem]{Proposition}
\newtheorem{corollary}[theorem]{Corollary}
\newtheorem{lemma}[theorem]{Lemma}
\theoremstyle{definition}

\theoremstyle{remark}
\newtheorem{remark}[theorem]{Remark}
\numberwithin{equation}{section}

\newcommand{\Om}{\Omega}
\newcommand{\Ga}{\Gamma}
\newcommand{\R}{\mathbb R}
\newcommand{\cH}{\mathcal H}
\newcommand{\pair}[2]{\left\langle #1,#2\right\rangle}
\newcommand{\dd}{\,\mathrm d}
\newcommand{\QT}{Q_T}
\newcommand{\ST}{\Sigma_T}
\title[Inverse problems for the Kelvin--Voigt equation]{Determination of a spatially varying viscosity coefficient in the Kelvin--Voigt equation}
\author[D. Qiu]{Dong Qiu}
\address{School of Mathematical Sciences, Zhejiang University, Hangzhou 310058, People's Republic of China.}
\email{qiudong@zju.edu.cn}

\author[S. Fu]{Song-Ren Fu}
\address{School of Mathematics and Statistics, Northwestern Polytechnical University, Xi'an 710129, People's Republic of China.}
\email{songrenfu@nwpu.edu.cn}

\author[X. Xu]{Xiang Xu}
\address{School of Mathematical Sciences and Center for Interdisciplinary Applied Mathematics, Zhejiang University, Hangzhou 310058, People's Republic of China.}
\email{xxu@zju.edu.cn}

\date{}

\begin{document}

\begin{abstract}
In this paper, we study the recovery of a spatially varying viscosity coefficient in the Kelvin--Voigt equation from the Dirichlet-to-Neumann (DN) map associated with the total elastic--viscous flux, for a known constant elastic background and zero initial data. We relate the dynamic DN map to a family of elliptic boundary value problems and derive an exact integral identity that is linear in the viscosity coefficient. This identity yields uniqueness and an explicit Fourier reconstruction formula. Under a uniform $C^2$ a priori bound, we establish logarithmic stability estimates from both weighted infinite-time data and finite-time boundary measurements. The finite-time estimate quantifies the improvement in the stability bound as the observation interval increases. Numerical experiments illustrate the effectiveness of the regularized Fourier reconstruction method.
\end{abstract}

\maketitle

\setlength{\parskip}{0pt}
\setlength{\abovedisplayskip}{4.5pt plus 2pt minus 1.5pt}
\setlength{\belowdisplayskip}{4.5pt plus 2pt minus 1.5pt} 

\section{Introduction}
\label{sec:introduction}

The Kelvin--Voigt equation models the dynamics of a viscoelastic solid, whose stress combines an elastic contribution depending on strain with a viscous contribution depending on strain rate.
In a scalar displacement model, the Kelvin--Voigt constitutive relation \(\sigma=E\nabla u+\eta\nabla\partial_t u\), together with the balance of linear momentum \(\rho\partial_t^2 u=\operatorname{div}\sigma\) in the absence of body forces, yields the equation
\begin{equation}
\rho\partial_t^2 u-\operatorname{div}(E\nabla u) -\operatorname{div}(\eta\nabla\partial_t u)=0,
\end{equation}
where \(\rho\) denotes the mass density, \(E\) is the elastic modulus, and \(\eta\) is the viscosity coefficient. For physical background of this model, we refer to \cite{Christensen1982,SerianiOliveira2020}.
Kelvin--Voigt descriptions are used to study material damping in polymer-based biomimetic beams \cite{EbrahimiEtAl2023}, the local viscoelastic behavior of the cytoplasm and cell membrane \cite{HangKangXuGao2021}, the solid-like state of certain aged protein condensates \cite{AlshareedahEtAl2024}, and the rheology of cells isolated from human brain tumors \cite{SauerEtAl2021}.
These applications motivate inverse problems for elastic and viscous coefficients from boundary measurements.
In this paper, we study the recovery of a spatially dependent viscosity coefficient in the Kelvin--Voigt equation with a known constant elastic background.

Let \(\Om\subset\R^n\) (\(n\ge2\)) be a bounded connected domain with smooth boundary \(\partial\Omega=\Ga\).
For given \(T>0\), we set 
\begin{equation}
Q_T\vcentcolon=(0,T)\times\Omega,\quad \ST\vcentcolon=(0,T)\times\Ga.
\end{equation}
We consider the following initial-boundary value problem for the Kelvin--Voigt equation
\begin{equation}\label{eq:ibvp}
\begin{cases}
\partial_t^2 u-\Delta u-\operatorname{div}(b(x)\nabla\partial_t u)=0 & \text{in }\QT,\\
u=f & \text{on }\ST,\\
u(0,\cdot)=\partial_t u(0,\cdot)=0 & \text{in }\Om.
\end{cases}
\end{equation}
Here, the mass density and elastic modulus are normalized to one, and \(b\) denotes the viscosity coefficient.

Fix constants \(0<b_*\le b^*<\infty\) and define the admissible class
\begin{equation}
\mathcal B\vcentcolon=\{b\in C^2(\overline\Om):b_*\le b(x)\le b^*\text{ for any }x\in\overline\Om\}.
\end{equation}
For the boundary conditions, we introduce the function space
\begin{equation}
\mathcal F_T\vcentcolon=\{f\in H^3(0,T;H^{3/2}(\Ga)):f(0)=\partial_t f(0)=0\},
\label{eq:control-space}
\end{equation}
equipped with the norm inherited from \(H^3((0,T);H^{3/2}(\Ga))\).
The initial traces in \eqref{eq:control-space} are the compatibility conditions for the zero initial data.
For \(b\in\mathcal B\), we formally define the dynamic Dirichlet-to-Neumann (DN) map by
\begin{equation}
\Lambda_b^Tf\vcentcolon=(\nabla u_b^f+b\nabla\partial_t u_b^f)\cdot\nu\bigr|_{\ST},
\label{eq:response}
\end{equation}
where \(u_b^f\) is a solution to the problem \eqref{eq:ibvp}, and $\nu$ denotes the outward unit normal vector field of $\Om$.
The boundary measurement is the normal trace of the total
elastic--viscous flux. Proposition~\ref{prop:wellposed} establishes well-posedness and the regularity needed to define the individual gradient traces $\nabla u|_{\Sigma_T}$ and $\nabla\partial_t u|_{\Sigma_T}$, so that
\begin{equation}
\Lambda_b^T\in\mathcal L(\mathcal F_T,\mathcal Y_T),\quad \mathcal Y_T=C([0,T];H^{1/2}(\Ga)).
\end{equation}
Here, $\mathcal L(X,Y)$ denotes the space of all bounded linear operators from the normed vector space $X$ to $Y$. 

We consider the following inverse problem:

\emph{Can the viscosity coefficient \(b\) be recovered from the boundary measurement \(\Lambda_b^T\)?}

We establish uniqueness in Theorem~\ref{thm:uniqueness}, derive a reconstruction formula in Theorem~\ref{thm:identification}, and prove stability estimates in Theorem~\ref{thm:stability}, respectively.

\subsection{Main theorems}
Our first result establishes the unique determination of \(b\) from the DN map \(\Lambda_b^T\) for arbitrary \(T>0\).

\begin{theorem}\label{thm:uniqueness}
Let \(T>0\) and \(b_1,b_2\in\mathcal B\). If
\begin{equation*}
\Lambda_{b_1}^T=\Lambda_{b_2}^T\quad {\rm in }\,\, \mathcal L(\mathcal F_T,\mathcal Y_T),
\end{equation*}
then \(b_1=b_2\) in \(\Om\).
\end{theorem}

Let \(s\ge0\) denote the Laplace parameter.
For \(\varphi\in H^{1/2}(\Gamma)\), let
\(U_b(s,\varphi)\in H^1(\Omega)\) solve the following problem
\begin{equation}\label{eq:elliptic-intro}
-\operatorname{div}\bigl((1+sb)\nabla U\bigr)+s^2U=0\quad\text{in }\Omega, \quad U|_\Gamma=\varphi.
\end{equation}
The elliptic conormal DN map
\(N_b(s):H^{1/2}(\Gamma)\to H^{-1/2}(\Gamma)\) is defined by
\begin{equation}\label{conormal-DN-real}
\langle N_b(s)\varphi,\psi\rangle=\int_\Omega (1+sb)\nabla U_b(s,\varphi)\cdot\nabla\overline{\Psi}\,dx+s^2\int_\Omega U_b(s,\varphi)\overline{\Psi}\,dx,
\end{equation}
where \(\psi\in H^{1/2}(\Gamma)\) and \(\Psi\in H^1(\Omega)\) is any function satisfying \(\Psi|_\Gamma=\psi\). Here, \(H^{-1/2}(\Gamma)\) denotes the continuous dual space of \(H^{1/2}(\Gamma)\), and the duality pairing \(\langle g,\psi\rangle_\Gamma\) is linear in \(g\) and conjugate-linear in \(\psi\).

To prove Theorem~\ref{thm:uniqueness}, we first recover the elliptic conormal DN map \(N_b(s)\) associated with \eqref{eq:elliptic-intro} from the time-dependent boundary data. Although \(N_b(0)\) is independent of \(b\), its derivative \(\partial_s N_b(0)\) depends linearly on \(b\). Evaluating the boundary pairing for \(N_b'(0)\) on the traces of suitable harmonic exponential functions yields an explicit formula for the Fourier transform of \(b\), as in the linearized Calder\'on problem \cite{Calderon1980,Uhlmann1992}.

Our second main result is the reconstruction formula.

\begin{theorem}\label{thm:identification}
Let \(T>0\). The dynamic DN map \(\Lambda_b^T\) determines the elliptic conormal DN map \(N_b(s)\) for any \(s\geq 0\), as well as the local holomorphic
extension of \(N_b(s)\) near \(s=0\).
Set \(B_b=N_b'(0)\), and let \(h_\varphi\) denote the harmonic extension of \(\varphi\in H^{1/2}(\Ga)\). Then
\begin{equation}\label{eq:main-derivative}
\pair{B_b\varphi}{\psi}=\int_\Om b\,\nabla h_\varphi\cdot\nabla\overline{h_\psi}\dd x, \quad
\varphi,\psi\in H^{1/2}(\Ga).
\end{equation}
For \(k\in\R^n\setminus\{0\}\), choose
\(\ell\in\R^n\) such that
\(\ell\cdot k=0\) and \(|\ell|=|k|/2\), and define
\begin{equation}\label{eq:harmonic-probes}
\zeta_1=\frac{ik}{2}+\ell,\quad\zeta_2=\frac{ik}{2}-\ell,\quad
f_k=e^{\zeta_1\cdot x}\big|_\Ga,\quad g_k=e^{\overline{\zeta_2}\cdot x}\big|_\Ga.
\end{equation}
With the convention
\(\mathcal F_+b(k)=\int_\Om b(x)e^{ik\cdot x}\dd x\),
we have
\begin{equation}\label{eq:fourier-reconstruction}
\mathcal F_+b(k)=-\frac{2}{|k|^2}\pair{B_bf_k}{g_k},\quad k\neq 0.
\end{equation}
Moreover, for each coordinate function \(x_j\),
\begin{equation}\label{eq:zero-frequency}
\mathcal F_+b(0)=\pair{B_b(x_j|_\Ga)}{x_j|_\Ga}.
\end{equation}
\end{theorem}

\begin{remark}
The identity \eqref{eq:main-derivative} is the standard linearized Calder\'on identity at the constant conductivity \(1\), with \(b\) as the perturbation. In the present setting, the identity follows by differentiating \(N_b(s)\) with respect to \(s\) at \(s=0\). This step requires only a local holomorphic extension of \(N_b\) near zero.
\end{remark}

For the stability estimates, we use the bounded admissible class
\begin{equation}
\mathcal B_M=\{b\in\mathcal B:\|b\|_{C^2(\overline\Om)}\le M\},
\end{equation}
where $M>0$ is fixed. Define the finite-time data discrepancy by
\begin{equation}
d_T(b_1,b_2)=\|\Lambda_{b_1}^T-\Lambda_{b_2}^T\|_{\mathcal L(\mathcal F_T,\mathcal Y_T)}.
\end{equation}
To specify the infinite-time measurement data, we fix \(0<\tau<T\) and a nonnegative compactly supported function \(a\in C_c^\infty(0,\tau)\) with \(a\not\equiv0\), and set
\begin{equation}\label{eq:fixed-pulse}
A_0=\int_0^\infty a(t)\dd t>0,\quad A_1=\int_0^\infty ta(t)\dd t.
\end{equation}
For compactly supported boundary data \(f\), extended by zero to \((0,\infty)\), let \(u_b^f\) be the corresponding solution with zero initial data. We define
\begin{equation}\label{def:R-bf}
\mathcal R_b(f)(t):=\bigl(\nabla u_b^f(t)+b\nabla\partial_t u_b^f(t)\bigr)\cdot\nu\big|_{\Ga},\quad t>0.
\end{equation} 
For \(a\) as in \eqref{eq:fixed-pulse} and \(\varphi\in H^{3/2}(\Ga)\), define
\begin{equation}\label{Y-bt-varphi}
Y_b(t,\varphi):=\mathcal R_b(a\varphi)(t),\quad (\Lambda_b^a\varphi)(t):=Y_b(t,\varphi).
\end{equation}
The time-dependent factor \(a\) is fixed, while the spatial boundary function \(\varphi\) varies.
We regard \(\Lambda_b^a\) as an operator from
\(H^{3/2}(\Ga)\) into the weighted space
\begin{equation}
\mathcal Y_\infty:= L^1\bigl((0,\infty),(1+t)\dd t;H^{-1/2}(\Ga)\bigr).
\end{equation}
For two coefficients \(b_1,b_2\), define the infinite-time data discrepancy by
\begin{align}
\delta_\infty(b_1,b_2)&:=\|\Lambda_{b_1}^a-\Lambda_{b_2}^a\|_{\mathcal L(H^{3/2}(\Ga),\mathcal Y_\infty)}\notag\\
&=\sup_{\|\varphi\|_{H^{3/2}(\Ga)}=1}\int_0^\infty (1+t)\|Y_{b_1}(t,\varphi)-Y_{b_2}(t,\varphi)\|_{H^{-1/2}(\Ga)}\dd t.
\end{align}

For \(r>0\), we define
\begin{equation}\label{eq:stability-moduli}
L(r)=\log\left(3+\frac{1}{r}\right),\quad \omega_\infty(r)=\frac{1}{L^2(r)},\quad \omega(r)=\frac{1}{L(r)},
\end{equation}
and set \(\omega_\infty(0)=\omega(0)=0\).
With the moduli in \eqref{eq:stability-moduli}, we obtain the following stability estimates under a uniform \(C^2\) bound.

\begin{theorem}\label{thm:stability}
Let \(M>0\), let \(b_1,b_2\in\mathcal B_M\), and fix the function \(a\) and \(\tau\) as in \eqref{eq:fixed-pulse}.
For any \(T>\tau\), there exists a constant \(C_T>0\) such that
\begin{equation}\label{eq:finite-single-log}
\|b_1-b_2\|_{L^2(\Om)}\le C_T\omega\bigl(d_T(b_1,b_2)\bigr).
\end{equation}
For the weighted infinite-time data, there exists \(C>0\) such that
\begin{equation}\label{eq:infinite-single-log}
\|b_1-b_2\|_{L^2(\Om)}\le C\omega_\infty\bigl(\delta_\infty(b_1,b_2)\bigr).
\end{equation}
The constant \(C\) depends only on \(\Om,n,b_*,b^*,M,a\), and \(\tau\), while \(C_T\) also depend on \(T\).
Moreover, for any \(h_0>0\), there exists \(C_{h_0}>0\), depending only on the same a priori parameters and \(h_0\), such that
\begin{equation}\label{eq:finite-observation-time}
\|b_1-b_2\|_{L^2(\Om)}\le\frac{C_{h_0}}{L_T\min\{L_T,h\}},\quad h=T-\tau\ge h_0,\quad L_T=L\bigl(d_T(b_1,b_2)\bigr).
\end{equation}
The constant \(C_{h_0}\) is independent of \(T\), and the right-hand side of \eqref{eq:finite-observation-time} is defined to be zero when \(d_T(b_1,b_2)=0\).
\end{theorem}

\begin{remark}
For fixed \(T>\tau\), the estimate \eqref{eq:finite-observation-time} gives a bound of order \(\frac{1}{L_T}\) as the data discrepancy tends to zero. When \(T-\tau\ge L_T\), it gives a bound of order \(\frac{1}{L_T^2}\), which is the logarithmic rate in \eqref{eq:infinite-single-log}. Thus \eqref{eq:finite-observation-time} quantifies the improvement in the stability bound from a longer observation interval at a given data discrepancy.
\end{remark}

\subsection{Related literature}

Inverse problems for viscoelastic equations have been studied under various governing models and observation mechanisms. Banks and Rosen \cite{BanksRosen1986} developed computational methods for recovering spatially varying stiffness and Kelvin--Voigt damping in Euler--Bernoulli beam models. Ammari, Seo, and Zhou \cite{AmmariSeoZhou2015} considered the reconstruction of shear modulus and viscosity from internal displacement measurements under time-harmonic excitation. Ikehata and Itou \cite{IkehataItou2012} used the enclosure method to recover geometric information about a cavity in a linearized Kelvin--Voigt body from infinitely many sets of transient boundary data. More recently, Jiang, Lin, and Nakamura \cite{JiangLinNakamura2026} established conditional uniqueness for the shear-wave speed in isotropic extended Maxwell and extended standard linear solid models from a single interior wave-field measurement.


Inverse problems for strongly damped wave equations have also been studied for various unknown coefficients and sources. These studies include the recovery of a stationary potential from a time-dependent Neumann measurement using a Carleman estimate \cite{Wu2012}, the identification of a zeroth-order coefficient in a transmission problem with Kelvin--Voigt damping \cite{ZhaoZhang2023}, and inverse problems for a time-dependent potential and a nonlinear coefficient in a strongly damped Westervelt equation \cite{LiLiZhang2024}. For a Kelvin--Voigt viscoelasticity system, a Carleman estimate and Lipschitz stability have been obtained for an inverse source problem \cite{ImanuvilovYamamoto2019}. Recently, Qiu et al.~\cite{QiuFuYeZhou2026} proved that the full displacement-to-traction map for a scalar Kelvin--Voigt equation over any fixed time interval uniquely determines a spatially varying elastic coefficient and a space- and time-dependent viscosity coefficient,
provided that the viscosity-induced metric is simple at each time. 

Li and Zhang \cite{LiZhang2024} recovered, up to isometry, the Riemannian metric for strongly damped wave equations on compact manifolds. In their setting, the elastic and damping terms are generated by the same Laplace--Beltrami operator, and the Laplace transform of the data provides access to its spectral information. In our setting, the elastic operator $-\Delta$ and the damping operator $-\operatorname{div}(b\nabla\cdot)$ need not commute. Thus, a simultaneous eigenfunction expansion is generally unavailable. Our approach instead relies on the elliptic conormal DN family associated with the coefficient $1+sb$.


The forward problem falls within the analytic semigroup theory of structural damping~\cite{ChenRussell1982,ChenTriggiani1989}.
Mugnolo's variational framework~\cite{Mugnolo2008} allows for spatially varying damping without requiring the elastic and damping operators to commute. Bucci~\cite{Bucci1992} studied Dirichlet boundary control for a strongly damped wave equation with constant damping.
We characterize the domain of the generator to show that the Dirichlet-to-Neumann map associated with the total flux is well defined. After the boundary input ends, the measured flux is analytic in time. Hence, exact data on any open interval after that time determine the
boundary flux for all subsequent times. For finite-time stability, we combine quantitative continuation with
exponential decay to estimate the unobserved part of the first time moment.


The rest of this paper is organized as follows. In Section~\ref{sec:forward}, we establish the well-posedness of the forward problem \eqref{eq:ibvp}
and show that the total-flux DN map is well defined.
In Section~\ref{sec:identification}, we recover the family of elliptic conormal DN maps from finite-time boundary data and derive an explicit Fourier reconstruction formula for \(b\), which also yields uniqueness of recovering $b$. In Section~\ref{sec:stability}, we prove logarithmic stability estimates for the recovery of \(b\) from both finite- and infinite-time data.
In Section~\ref{numerical}, we illustrate the effectiveness of the regularized Fourier reconstruction method through numerical experiments. In the appendix, we prove uniqueness from the boundary measurement corresponding to a single prescribed input.


\section{Well-posedness of the forward problem} \label{sec:forward}
In this section, we are concerned with the well-posedness of the problem \eqref{eq:ibvp}. To begin with, we introduce some useful notions.

Let $X$ be a Banach space with norm $\|\cdot\|_X$. For $k\in\mathbb N$ and $1\le p\le\infty$, we use the standard spaces $C^k([a,b];X)$ and $L^p(a,b;X)$, with norms
\begin{equation}
\|\varphi\|_{L^p(a,b;X)}\vcentcolon=\Big(\int_a^b\|\varphi(t)\|_X^p\,\mathrm dt\Big)^{\frac1p}\quad(1\le p<\infty),\quad \|\varphi\|_{L^\infty(a,b;X)}\vcentcolon=\operatorname*{ess\,sup}_{t\in(a,b)}\|\varphi(t)\|_X,
\end{equation}
\begin{equation}
\|\varphi\|_{C^k([a,b];X)}\vcentcolon=\max_{0\le l\le k}\max_{t\in [a,b]}\|\partial_t^l\varphi\|_{X}=\max_{0\le l\le k}\|\partial_t^l\varphi\|_{L^\infty(a,b;X)}.
\end{equation}
The Bochner--Sobolev space $H^m(0,T;X)$ is defined by
\begin{equation}
\begin{split}
H^m(0,T;X)\vcentcolon=&\{\varphi\in L^2(0,T;X): \partial_t^k\varphi\in L^2(0,T;X)\,\, \text{for}\,\, k=0,1,\cdots,m\}.
\end{split}
\end{equation}
When $X=L^2(\Omega)$ or $X=H^s(\Omega)$ with $s\ge0$, we write $\varphi(t,x)$ for a jointly measurable representative of $\varphi\in L^1_{\rm loc}(a,b;X)$, and $\varphi(t)$ for the corresponding function of $x$. In particular, $L^p(a,b;L^p(\Omega))=L^p((a,b)\times\Omega)$ for $1\le p<\infty$.

Set $H=L^2(\Om)$, $V=H_0^1(\Om)$, and $\cH=V\times H$, where $V$ is equipped with the norm $\|u\|_V=\|\nabla u\|_{L^2(\Om)}$.
Define the following two sesquilinear forms
\begin{equation*}
a_0(u,v)\vcentcolon=\int_\Om \nabla u\cdot\nabla\overline v\dd x,\quad
d_b(u,v)\vcentcolon=\int_\Om b\nabla u\cdot\nabla\overline v\dd x,\quad u,v\in V.
\end{equation*}
We write the homogeneous problem as a first-order evolution equation
on \(\cH=V\times H\). Define
\(\mathcal G_b:D(\mathcal G_b)\subset\cH\to\cH\) by
\begin{align}
D(\mathcal G_b)
&=
\left\{(u,v)\in V\times V:
-\Delta u-\operatorname{div}(b\nabla v)\in H
\right\},
\label{eq:Gdomain}\\
\mathcal G_b(u,v)
&=
\bigl(v,\Delta u+\operatorname{div}(b\nabla v)\bigr).
\end{align}
The expressions in \eqref{eq:Gdomain} are understood
in the distributional sense. We equip \(D(\mathcal G_b)\) with
the graph norm
\begin{equation}
\|x\|_{D(\mathcal G_b)}:=\|x\|_{\cH}+\|\mathcal G_b x\|_{\cH}.
\end{equation}
We have the following lemma.
\begin{lemma}\label{lem:semigroup}
For any \(b\in\mathcal B\), the operator \(\mathcal G_b\) generates an analytic contraction semigroup \(S_b(t)\) on \(\cH\).
There exists \(\theta\in(0,\pi/2)\), depending only on \(\Om\), \(b_*\), and \(b^*\), such that \(S_b\) extends
holomorphically to
\begin{equation}
\mathfrak S_\theta=\{z\in\mathbb C\setminus\{0\}:|\arg z|<\theta\}.
\end{equation}
For any compact set \(K\subset\mathfrak S_\theta\),
\begin{equation}
\sup_{b\in\mathcal B}\sup_{z\in K}\|S_b(z)\|_{\mathcal L(\cH)}<\infty.
\end{equation}
Moreover, there exist constants \(C,\omega>0\), independent of
\(b\in\mathcal B\), such that
\begin{equation}
\|S_b(t)\|_{\mathcal L(\cH)}+\|S_b(t)\|_{\mathcal L(D(\mathcal G_b))}\leq Ce^{-\omega t},\quad t\geq0.
\label{eq:exponential-decay}
\end{equation}
The domain of the generator $\mathcal G_b$ admits the characterization
\begin{equation}
D(\mathcal G_b)=\{(u,v)\in V\times V:u+bv\in H^2(\Om)\cap H_0^1(\Om)\}.
\label{eq:domain-y}
\end{equation}
The total-flux boundary measurement operator
\begin{equation}
\mathcal C_b(u,v):=\partial_\nu(u+bv)|_{\Ga}
\end{equation}
belongs to
\(\mathcal L(D(\mathcal G_b),H^{1/2}(\Ga))\).
Its operator norm is uniformly bounded for \(b\in\mathcal B_M\).
\end{lemma}

\begin{proof}
We set \(\mathbf V=V\times V\), which is a dense subspace of
\(\cH=V\times H\), and define
\begin{equation}
\boldsymbol a_b\bigl((u,v),(\phi,\psi)\bigr)=-a_0(v,\phi)+a_0(u,\psi)+d_b(v,\psi).
\end{equation}
The bounds \(b_*\leq b\leq b^*\) imply that \(\boldsymbol a_b\) is continuous on \(\mathbf V\), uniformly
for \(b\in\mathcal B\). Moreover, for \(x=(u,v)\in\mathbf V\), we have
\begin{equation}
\operatorname{Re}\boldsymbol a_b(x,x)=d_b(v,v)\geq0,\quad |\operatorname{Im}\boldsymbol a_b(x,x)|\leq 2\|u\|_V\|v\|_V.
\end{equation}
The shifted form \(\boldsymbol a_b^+(x,y)=\boldsymbol a_b(x,y)+(x,y)_{\cH}\) satisfies
\begin{equation}
\operatorname{Re}\boldsymbol a_b^+(x,x)=\|u\|_V^2+\|v\|_H^2+d_b(v,v)\geq c\|x\|_{\mathbf V}^2,
\end{equation}
where \(c>0\) is independent of \(b\). For \(x=(u,v)\in\mathbf V\),
\begin{equation}
\bigl|\operatorname{Im}\boldsymbol a_b^+(x,x)\bigr|\leq 2\|u\|_V\|v\|_V\leq b_*^{-1/2}\bigl(\|u\|_V^2+b_*\|v\|_V^2\bigr)\leq b_*^{-1/2} \operatorname{Re}\boldsymbol a_b^+(x,x).
\end{equation}
Thus the sectoriality constant is independent of
\(b\in\mathcal B\).

Testing the identity for the operator associated with
\(\boldsymbol a_b\) against \((\phi,0)\) and \((0,\psi)\)
shows that this operator is \(-\mathcal G_b\), with domain \eqref{eq:Gdomain}. The form generation theorem
\cite[Theorem~2.3]{Mugnolo2008} therefore gives an analytic contraction semigroup \(S_b\). Since the sectorial form estimates are uniform in \(b\), the
semigroups extend holomorphically to a common sector and are uniformly bounded on any compact subset of that sector.

For a solution with initial data in \(D(\mathcal G_b)\), write \(v=\partial_t u\) and define the energy functional
\begin{equation}
E(t)=\frac12\bigl(\|v(t)\|_H^2+\|u(t)\|_V^2\bigr).
\end{equation}
For \(\varepsilon>0\), we introduce the modified energy functional
\begin{equation}
\mathcal E_\varepsilon(t)=E(t)+\varepsilon\operatorname{Re}(u(t),v(t))_H+\frac{\varepsilon}{2}d_b(u(t),u(t)).
\end{equation}
By Poincar\'e's inequality and \(b\leq b^*\),
\(\mathcal E_\varepsilon\) is uniformly equivalent to \(E\)
when \(\varepsilon\) is sufficiently small. Differentiating $\mathcal E_\varepsilon(t)$ gives
\begin{equation}
\partial_t\mathcal E_\varepsilon(t)=-d_b(v,v)+\varepsilon\bigl(\|v\|_H^2-\|u\|_V^2\bigr).
\end{equation}
Let \(C_P\) be the Poincar\'e constant such that
\(\|v\|_H^2\leq C_P^2\|v\|_V^2\). Hence, choosing \(\varepsilon C_P^2<b_*/2\), we obtain
\begin{equation}
\partial_t\mathcal E_\varepsilon(t)\leq-\frac{b_*}{2}\|v\|_V^2-\varepsilon\|u\|_V^2\leq -c\mathcal E_\varepsilon(t),
\end{equation}
with \(c>0\) independent of \(b\). Using the density of \(D(\mathcal G_b)\) in \(\cH\), we derive
\begin{equation}
\|S_b(t)\|_{\mathcal L(\cH)}\leq Ce^{-\omega t}.
\end{equation}
For \(x\in D(\mathcal G_b)\), the identity \(\mathcal G_bS_b(t)x=S_b(t)\mathcal G_bx\) gives the same estimate in the graph norm. Thus, the estimate \eqref{eq:exponential-decay} holds.

For \(u,v\in V\), let
\begin{equation}
y=u+bv,\quad r=-\Delta u-\operatorname{div}(b\nabla v).
\end{equation}
Since \(b\in C^2(\overline\Om)\), we have \(y\in H_0^1(\Om)\) and, in the distributional sense,
\begin{equation}
r=-\Delta y+\operatorname{div}(v\nabla b).
\end{equation}
Using $\operatorname{div}(v\nabla b)\in L^2(\Om)$, Dirichlet elliptic regularity therefore gives
\begin{equation}
r\in L^2(\Om)\Longleftrightarrow y\in H^2(\Om)\cap H_0^1(\Om),
\end{equation}
which proves \eqref{eq:domain-y}. If \(b\in\mathcal B_M\),
the same regularity estimate yields
\begin{equation}
\|u+bv\|_{H^2(\Om)}\leq C_M\bigl(\|(u,v)\|_{\cH}+\|\mathcal G_b(u,v)\|_{\cH}\bigr).
\end{equation}

Finally, $\nabla u+b\nabla v=\nabla(u+bv)-v\nabla b.$ Because \(v\in H_0^1(\Om)\), the trace of \(v\nabla b\)
vanishes on \(\Ga\). Thus the normal component of the total flux is \(\partial_\nu(u+bv)\). The \(H^2\) normal-trace estimate proves that \(\mathcal C_b:D(\mathcal G_b)\to H^{1/2}(\Ga)\) is bounded, with a uniform bound for \(b\in\mathcal B_M\). This completes the proof.
\end{proof}

We next state the well-posedness result for the forward problem \eqref{eq:ibvp}.
\begin{proposition}\label{prop:wellposed}
Let \(T>0\), \(b\in\mathcal B\), and \(f\in\mathcal F_T\). The problem \eqref{eq:ibvp} has a
unique solution \(u=u_b^f\) satisfying
\begin{equation}
u\in C^1([0,T];H^1(\Om))\cap C^2([0,T];L^2(\Om)),\quad u+b\partial_t u\in C([0,T];H^2(\Om)).
\label{eq:strong-solution}
\end{equation}
The DN map satisfies
\begin{equation}
\Lambda_b^T f=\partial_\nu(u+b\partial_t u)-\partial_t f\,\partial_\nu b\in C([0,T];H^{1/2}(\Ga)).
\label{eq:response-intrinsic}
\end{equation}
Furthermore, for each fixed \(M>0\), there is a constant
\(C_{T,M}>0\), independent of \(b\in\mathcal B_M\) and
\(f\in\mathcal F_T\), such that
\begin{align*}
&\|u\|_{C^1([0,T];H^1(\Om))}
+\|u\|_{C^2([0,T];L^2(\Om))}\\
&\quad
+\|u+b\partial_t u\|_{C([0,T];H^2(\Om))}
+\|\Lambda_b^T f\|_{C([0,T];H^{1/2}(\Ga))}
\leq C_{T,M}\|f\|_{\mathcal F_T}.
\end{align*}
\end{proposition}

\begin{proof}
We first reduce the equation to one with homogeneous boundary data by the standard lifting. More precisely, for given \(\varphi\in H^{3/2}(\Ga)\), define
\(E\varphi\in H^2(\Om)\) as the unique solution of
\begin{equation}
\begin{cases}
-\Delta(E\varphi)=0 & \text{in }\Om,\\
E\varphi=\varphi & \text{on }\Ga.
\end{cases}
\end{equation}
Standard elliptic regularity implies that
\(E:H^{3/2}(\Ga)\rightarrow H^2(\Om)\) is a bounded linear operator satisfying
\begin{equation}
\|E\varphi\|_{H^2(\Om)}
\le C\|\varphi\|_{H^{3/2}(\Ga)}.
\end{equation}
Set \(p(t)=Ef(t)\) and \(w=u-p\). Using
\(f(0)=\partial_t f(0)=0\), we have \(p(0)=\partial_t p(0)=0\).
The state \(X=(w,\partial_t w)\) then solves
\begin{equation}
\partial_t X=\mathcal G_bX+G,\quad X(0)=0,\quad G=\bigl(0,-\partial_t^2 p+\Delta p+\operatorname{div}(b\nabla \partial_t p)\bigr).
\label{eq:lifted}
\end{equation}
The boundedness of \(E\) gives \(p\in H^3((0,T);H^2(\Om))\). Hence \(G\in H^1((0,T);\cH)\), with
\begin{equation}
\|G\|_{H^1((0,T);\cH)}\leq C_M\|f\|_{\mathcal F_T}.
\end{equation}
The constant is uniform for \(b\in\mathcal B_M\).

Note that
\begin{equation}
X(t)=\int_0^t S_b(t-s)G(s)\dd s.
\end{equation}
Integration by parts in this convolution yields
\begin{equation}
\mathcal G_bX(t)=-G(t)+S_b(t)G(0)+\int_0^t S_b(t-s)\bigl(\partial_t G\bigr)(s)\dd s.
\end{equation}
In particular, the semigroup bounds of Lemma~\ref{lem:semigroup} imply that \(X\in C([0,T];D(\mathcal G_b))\cap C^1([0,T];\cH)\) and
\begin{equation}
\|X\|_{C([0,T];D(\mathcal G_b))}+\|\partial_t X\|_{C([0,T];\cH)}\leq C_{T,M}\|f\|_{\mathcal F_T}.
\end{equation}
The domain characterization \eqref{eq:domain-y}, together with the regularity of \(p\), now gives \eqref{eq:strong-solution} and the asserted estimate for solutions. Since multiplication by \(b^{-1}\) is bounded on \(H^2(\Om)\), the identity \(\partial_t u+b^{-1}u=b^{-1}(u+b\partial_t u)\), with \(u(0)=0\), is an \(H^2(\Om)\)-valued ordinary differential equation. Thus \(u\in C^1([0,T];H^2(\Om))\), and both gradient traces in \eqref{eq:response} are well defined.

To prove uniqueness of solutions, let \(u\) be any solution in the class \eqref{eq:strong-solution}. Then \(X=(u-p,\partial_t u-\partial_t p)\) belongs to \(C([0,T];D(\mathcal G_b))\cap C^1([0,T];\cH)\) and satisfies \eqref{eq:lifted}. Uniqueness for the abstract Cauchy problem therefore proves uniqueness of \(u\).
It also shows that the solution is independent of the chosen trace lifting.

Since \(b\) is independent of time, we have
\begin{equation}
\nabla u+b\nabla\partial_t u=\nabla(u+b\partial_t u)-\partial_t u\nabla b.
\end{equation}
Taking boundary traces and using \(\partial_t u|_\Ga=\partial_t f\), we obtain \eqref{eq:response-intrinsic}. In terms of the homogeneous
state, the same trace can be written as
\begin{equation}
\Lambda_b^T f=\mathcal C_b(w,\partial_t w)+\partial_\nu p+b|_\Ga\,\partial_\nu \partial_t p.
\end{equation}
By Lemma~\ref{lem:semigroup}, \(\mathcal C_b\) is uniformly bounded on \(D(\mathcal G_b)\) for \(b\in\mathcal B_M\). The normal-trace map \(H^2(\Om)\to H^{1/2}(\Ga)\) is bounded, and multiplication by \(b|_\Ga\) is uniformly bounded on \(H^{1/2}(\Ga)\). Hence it follows that
\begin{equation}
\|\Lambda_b^T f\|_{C([0,T];H^{1/2}(\Ga))}\leq C_{T,M}\|f\|_{\mathcal F_T}.
\end{equation}
Combining this with the estimate of solutions completes the proof.
\end{proof}

The next lemma gives the time regularity and decay of \(\mathcal R_b(f)\) defined in \eqref{def:R-bf}.
\begin{lemma}\label{lem:tail}
Let \(M>0\), \(0<\tau<T\), \(b\in\mathcal B_M\), and
\(f\in\mathcal F_T\) vanish on \((\tau,T)\). Extend \(f\) by zero to
\(\mathbb R_+\). Then \(\mathcal R_b(f)\) is real analytic on
\((\tau,\infty)\), and
\begin{equation}
\|\mathcal R_b(f)(t)\|_{H^{1/2}(\Gamma)}
\le C_{T,M}e^{-\omega(t-\tau)}\|f\|_{\mathcal F_T},
\quad t>\tau.
\label{eq:output-decay}
\end{equation}
The constants and the rate \(\omega>0\) are independent of \(b\) and \(f\).
\end{lemma}

\begin{proof}
Since \(f\in H^3((0,T);H^{3/2}(\Gamma))\) vanishes on \((\tau,T)\), its time derivatives of orders at most two vanish at
\(t=\tau\). Thus its zero extension belongs locally to \(H^3(\mathbb R_+;H^{3/2}(\Gamma))\). Since \(f(t)=0\) for \(t\ge\tau\), the lifting \(p(t)=Ef(t)\) and the forcing term \(G(t)\) in \eqref{eq:lifted} both vanish for \(t\ge\tau\). Hence, we have
\begin{equation}
X(t)=S_b(t-\tau)X(\tau),\quad \mathcal R_b(f)(t)=\mathcal C_bS_b(t-\tau)X(\tau),\quad t>\tau.
\label{eq:homogeneous-tail}
\end{equation}
Moreover, \(X(\tau)\in D(\mathcal G_b)\), with
\begin{equation}
\|X(\tau)\|_{D(\mathcal G_b)}\le C_{T,M}\|f\|_{\mathcal F_T}.
\end{equation}

For \(x\in D(\mathcal G_b)\), the functions \(S_b(z)x\) and
\(\mathcal G_bS_b(z)x=S_b(z)\mathcal G_bx\) are holomorphic in
\(\mathfrak S_\theta\). Thus \(S_b(z)x\) is holomorphic in the graph
norm. Applying the bounded operator \(\mathcal C_b\) proves the
asserted analyticity of \(\mathcal R_b(f)\). Using \eqref{eq:homogeneous-tail}, the uniform boundedness of
\(\mathcal C_b\), and the graph-norm decay estimate for \(S_b(t)\),
we obtain
\begin{equation}
\|\mathcal R_b(f)(t)\|_{H^{1/2}(\Gamma)}\le C_M e^{-\omega(t-\tau)} \|X(\tau)\|_{D(\mathcal G_b)} \le C_{T,M}e^{-\omega(t-\tau)}\|f\|_{\mathcal F_T}.
\end{equation}
Thus, the estimate \eqref{eq:output-decay} follows.

\end{proof}

\begin{remark}\label{rem:tail-continuation}
Fix an input \(f\) satisfying the conditions of Lemma~\ref{lem:tail}.
If
\[
\mathcal R_{b_1}(f)(t)=\mathcal R_{b_2}(f)(t)
\quad\text{in }H^{1/2}(\Ga),\quad t\in I,
\]
for some nonempty open interval \(I\subset(\tau,\infty)\), then the same equality holds for all \(t>\tau\). Indeed, both boundary fluxes are real analytic in time by Lemma~\ref{lem:tail}, so the conclusion follows from the identity theorem for real-analytic functions.
\end{remark}

\section{Uniqueness and reconstruction formula}\label{sec:identification}
In this section, we show that the finite-time boundary map \(\Lambda_b^T\) determines \(b\) and yields an explicit reconstruction formula.

\subsection{From the dynamic DN map to the elliptic DN map}
We now relate the dynamic boundary map to the conormal DN map \(N_b(s)\) associated with the problem \eqref{eq:elliptic-intro}. It suffices to use boundary inputs of the form \(f(t,x)=a(t)\varphi(x)\), with \(a\) fixed as in
\eqref{eq:fixed-pulse}.
\begin{proposition}\label{prop:laplace-identification}
Let \(b\in\mathcal B\), and let \(a\) be fixed in \eqref{eq:fixed-pulse}. For any
\(\varphi\in H^{3/2}(\Gamma)\) and \(s\ge0\), it holds that
\begin{equation}
\int_0^\infty e^{-st}Y_b(t,\varphi)\,\mathrm dt=\widehat a(s)N_b(s)\varphi\quad {\rm in}\,\, H^{-1/2}(\Gamma),
\label{eq:laplace-transfer}
\end{equation}
where \(\widehat a(s)=\int_0^\infty e^{-st}a(t)\,\mathrm dt\) and \(Y_b(t,\varphi)\) is given in \eqref{Y-bt-varphi}.
Moreover, \(\Lambda_b^T\) determines \(N_b(s)\in\mathcal L(H^{1/2}(\Gamma),H^{-1/2}(\Gamma))\) for any \(s\ge0\).
\end{proposition}

\begin{proof}
Fix \(\varphi\in H^{3/2}(\Gamma)\) and set \(f(t)=a(t)\varphi\). Let \(p=Ef\), \(w=u-p\), and \(X=(w,\partial_t w)\), as in
Proposition~\ref{prop:wellposed}. Since \(f=a\varphi\) vanishes for \(t\ge\tau\), so do \(p\) and the forcing term \(G\) in \eqref{eq:lifted}. Thus, \(X(t)=S_b(t-\tau)X(\tau)\) for \(t\ge\tau\), and the graph-norm decay of \(S_b(t)\) implies $X\in L^1\bigl((0,\infty);D(\mathcal G_b)\bigr).$
Thus, for \(s\ge0\), the Laplace transform
\(\widehat X(s)\) is a \(D(\mathcal G_b)\)-valued Bochner integral, and
\begin{equation}
\widehat X(s)=(\widehat w(s),s\widehat w(s)),\quad
\int_0^\infty e^{-st}\mathcal C_bX(t)\,\mathrm dt=\mathcal C_b\widehat X(s).
\end{equation}

The regularity of \(u\) and the graph-norm decay of \(X(t)\) justify taking the Laplace transform of \eqref{eq:ibvp} for \(s\ge0\). Using the zero initial data, we obtain
\begin{equation}
-\operatorname{div}\bigl((1+sb)\nabla\widehat u(s)\bigr)
+s^2\widehat u(s)=0
\quad\text{in }\Om,\quad
\widehat u(s)|_\Gamma=\widehat a(s)\varphi.
\end{equation}
By uniqueness of the solution to \eqref{eq:elliptic-intro}, we have \(\widehat u(s)=\widehat a(s)U_b(s,\varphi)\). The boundary measurement and normal trace operators are bounded in the graph norm and the \(H^2(\Om)\) norm, respectively, so they commute with the Laplace integral. Using \eqref{eq:response-intrinsic} and \(\widehat u(s)|_\Ga=\widehat a(s)\varphi\), we obtain
\begin{equation}
\begin{aligned}
\widehat Y_b(s,\varphi)=\partial_\nu\bigl((1+sb)\widehat u(s)\bigr)
-s\widehat a(s)\varphi\,\partial_\nu b=\bigl((1+sb)\nabla\widehat u(s)\bigr)\cdot\nu\big|_\Ga=\widehat a(s)N_b(s)\varphi.
\end{aligned}
\end{equation}
Hence \eqref{eq:laplace-transfer} follows.

For given \(\varphi\in H^{3/2}(\Gamma)\),
\(\Lambda_b^T\) gives \(Y_b(\,\cdot\,,\varphi)\) on \([0,T]\).
By Lemma~\ref{lem:tail}, the values of \(Y_b(\,\cdot\,,\varphi)\) on \((\tau,T)\) uniquely determine this real-analytic function on \((\tau,\infty)\), and hence its Laplace transform for all \(s\ge0\). As \(a\ge0\) and \(a\not\equiv0\), we have \(\widehat a(s)>0\). Thus \eqref{eq:laplace-transfer} determines \(N_b(s)\varphi\). Finally, the boundedness of \(N_b(s)\) and the density of \(H^{3/2}(\Gamma)\) in \(H^{1/2}(\Gamma)\) determine \(N_b(s)\) for any \(\varphi\in H^{1/2}(\Gamma)\). This completes the proof.
\end{proof}

We next examine the dependence of \(N_b(s)\) on \(s\) near zero and identify its first-order term. We have the following lemma.
\begin{lemma}\label{lem:derivative}
Set \(N_0=N_b(0)\), which is independent of \(b\).
There exists \(r>0\), depending only on \(\Omega\) and
\(b^*\), such that, for every \(b\in\mathcal B\), the map
\(N_b(s)\) admits a holomorphic extension to \(|z|<r\). Moreover,
\begin{equation}
 N_b(z)=N_0+zB_b+O(z^2)\quad {\rm in}\,\, \mathcal L(H^{1/2}(\Ga),H^{-1/2}(\Ga)),
\label{eq:local-expansion}
\end{equation}
where \(B_b=N_b'(0)\) is given by \eqref{eq:main-derivative}.
\end{lemma} 

\begin{proof}
We equip \(V=H_0^1(\Omega)\) with the norm
\(\|v\|_V=\|\nabla v\|_{L^2(\Omega)}\), and consider the forms
\begin{equation}
\mathfrak a_{b,z}(u,v)=\int_\Omega (1+zb)\nabla u\cdot\nabla\overline v\,\mathrm dx+z^2\int_\Omega u\overline v\,\mathrm dx.
\end{equation}
By Poincaré's inequality, we have
\begin{equation}
|\mathfrak a_{b,z}(u,v)-\mathfrak a_{b,0}(u,v)|\le \bigl(|z|b^*+|z|^2C_P^2\bigr)\|u\|_V\|v\|_V.
\end{equation}
Choose \(r>0\) such that
\begin{equation}
rb^*+r^2C_P^2<\frac12.
\end{equation}
Since \(C_P\) depends only on \(\Omega\), this choice is uniform
for \(b\in\mathcal B\). Let \(A_{b,z}:V\to V^*\) be the operator induced by
\(\mathfrak a_{b,z}\). The perturbation estimate and the Neumann series argument imply that \(A_{b,z}\) is invertible for \(|z|<r\). Its inverse depends holomorphically on \(z\) and is uniformly bounded for \(b\in\mathcal B\).

Let \(h_\varphi\) be the harmonic extension of
\(\varphi\in H^{1/2}(\Gamma)\), and set
\(w_b(z,\varphi)=U_b(z,\varphi)-h_\varphi\in V\).
Testing the weak equation with \(v\in V\) and using
\begin{equation}
\int_\Omega \nabla h_\varphi\cdot\nabla\overline v\,\mathrm dx=0,
\end{equation}
we obtain
\begin{equation}
\mathfrak a_{b,z}(w_b(z,\varphi),v)=-z\int_\Omega b\nabla h_\varphi\cdot\nabla\overline v\,\mathrm dx-z^2\int_\Omega h_\varphi\overline v\,\mathrm dx.
\end{equation}
The two terms on the right-hand side of the equation for
\(w_b(z,\varphi)\) are polynomial in \(z\). Since
\(A_{b,z}^{-1}\) is holomorphic, so is
\(U_b(z,\varphi)=h_\varphi+w_b(z,\varphi)\). The uniform bound for \(A_{b,z}^{-1}\), together with
\(\|h_\varphi\|_{H^1(\Omega)} \le C\|\varphi\|_{H^{1/2}(\Gamma)}\), yields
\begin{equation}
\|U_b(z,\varphi)-h_\varphi\|_{H^1(\Omega)}\le C|z|\,\|\varphi\|_{H^{1/2}(\Gamma)}, \quad |z|<r,
\end{equation}
with \(C\) independent of \(b\in\mathcal B\). For \(|z|<r\), we define \(N_b(z)\) by
\begin{equation}
\pair{N_b(z)\varphi}{\psi}=\int_\Omega (1+zb)\nabla U_b(z,\varphi)\cdot\nabla\overline{h_\psi}\,\mathrm dx
+z^2\int_\Omega U_b(z,\varphi)\overline{h_\psi}\,\mathrm dx.
\end{equation}
This agrees with the conormal DN map \eqref{conormal-DN-real} for real \(z\ge0\) and is holomorphic in the operator norm.
Since \(U_b(z,\varphi)-h_\varphi\in H_0^1(\Omega)\) and
\(h_\psi\) is harmonic, subtraction of the identity at \(z=0\)
gives
\begin{equation}
\pair{(N_b(z)-N_0)\varphi}{\psi}=z\int_\Omega b\nabla U_b(z,\varphi)\cdot\nabla\overline{h_\psi}\,\mathrm dx+z^2\int_\Omega U_b(z,\varphi)\overline{h_\psi}\,\mathrm dx.
\end{equation}
Hence the expansion \eqref{eq:local-expansion} holds in operator norm, and
\begin{equation}
\pair{N_b'(0)\varphi}{\psi}=\int_\Omega b\nabla h_\varphi\cdot\nabla\overline{h_\psi}\,\mathrm dx.
\end{equation}
This completes the proof of Lemma~\ref{lem:derivative}.
\end{proof}

\subsection{Proof of Theorems~\ref{thm:identification} and \ref{thm:uniqueness}}
Before proving Theorems~\ref{thm:uniqueness} and \ref{thm:identification}, we give a relation between $B_b$ and $Y_b$.
\begin{proposition}\label{prop:moment-identity}
Let $a,A_0,A_1$ be given in \eqref{eq:fixed-pulse}. For every \(b\in\mathcal B\) and
\(\varphi\in H^{3/2}(\Gamma)\),
\begin{equation}
B_b\varphi=-\frac{1}{A_0}\int_0^\infty tY_b(t,\varphi)\,\mathrm dt+\frac{A_1}{A_0^2}\int_0^\infty Y_b(t,\varphi)\,\mathrm dt.
\end{equation}
Moreover, for \(b_1,b_2\in\mathcal B\), it holds that
\begin{equation}\label{eq:difference-moment}
(B_{b_1}-B_{b_2})\varphi=-\frac{1}{A_0}\int_0^\infty t\bigl(Y_{b_1}(t,\varphi)-Y_{b_2}(t,\varphi)\bigr)\,\mathrm dt.
\end{equation}
\end{proposition}

\begin{proof}
By Proposition~\ref{prop:wellposed} and Lemma~\ref{lem:tail}, we have
\begin{equation}
\int_0^\infty (1+t)\|Y_b(t,\varphi)\|_{H^{1/2}(\Gamma)}\,\mathrm dt<\infty.
\end{equation}
Thus, the Laplace integral in \eqref{eq:laplace-transfer}
is differentiable at \(s=0\), with
\begin{equation}
\frac{\mathrm d}{\mathrm ds}
\int_0^\infty e^{-st}Y_b(t,\varphi)\,\mathrm dt\big|_{s=0}=-\int_0^\infty tY_b(t,\varphi)\,\mathrm dt.
\end{equation}
Using \(\widehat a(0)=A_0\), \(\widehat a'(0)=-A_1\), \(N_b(0)=N_0\), and \(N_b'(0)=B_b\), we evaluate \eqref{eq:laplace-transfer} and its derivative at \(s=0\) to obtain
\begin{equation}
\int_0^\infty Y_b(t,\varphi)\,\mathrm dt=A_0N_0\varphi,\quad  -\int_0^\infty tY_b(t,\varphi)\,\mathrm dt=-A_1N_0\varphi+A_0B_b\varphi.
\end{equation}
Subtracting the identities for \(b_1\) and \(b_2\) gives \eqref{eq:difference-moment} as desired.
\end{proof}
We are now in a position to prove Theorems~\ref{thm:uniqueness}--\ref{thm:identification}.
\medskip

\emph{Proof of Theorem~\ref{thm:identification}.}
By Proposition~\ref{prop:laplace-identification}, the finite-time boundary measurement $\Lambda_b^T$ determines \(N_b(s)\) for all \(s\ge0\). The local holomorphic extension of \(N_b\) near zero, established in Lemma~\ref{lem:derivative}, then determines
\(B_b=N_b'(0)\). Moreover, \eqref{eq:main-derivative} follows.

Fix \(k\in\mathbb R^n\setminus\{0\}\), and choose
\(\zeta_1,\zeta_2\) as in \eqref{eq:harmonic-probes}. Direct
calculation gives
\begin{equation}
\zeta_j\cdot\zeta_j=0,\quad \zeta_1+\zeta_2=ik,\quad \zeta_1\cdot\zeta_2=-\frac{|k|^2}{2}.
\end{equation}
Hence the exponential functions defining \(f_k\) and \(g_k\)
are harmonic. In \eqref{eq:main-derivative}, the complex
conjugate of the harmonic extension of \(g_k\) is
\(e^{\zeta_2\cdot x}\). Therefore, we obtain
\begin{equation}
\pair{B_bf_k}{g_k}=(\zeta_1\cdot\zeta_2)\int_\Omega b(x)e^{(\zeta_1+\zeta_2)\cdot x}\,\mathrm dx=-\frac{|k|^2}{2}\mathcal F_+b(k).
\end{equation}
Thus the formula \eqref{eq:fourier-reconstruction} follows.

For \(k=0\), apply \eqref{eq:main-derivative} with \(\varphi=\psi=x_j|_\Gamma\). Since \(x_j\) is harmonic and \(|\nabla x_j|^2=1\), we can derive \eqref{eq:zero-frequency}. Thus the Fourier transform of the zero extension of \(b\) is known for all \(k\in\mathbb R^n\). Its injectivity therefore determines \(b\) uniquely in \(\Omega\). Thus, the proof is finished. \hfill $\square$

\medskip

\emph{Proof of Theorem~\ref{thm:uniqueness}.}
Assume that \(\Lambda_{b_1}^T=\Lambda_{b_2}^T\). Proposition~\ref{prop:laplace-identification} gives
\(N_{b_1}(s)=N_{b_2}(s)\) for \(s\ge0\). By Lemma~\ref{lem:derivative}, their derivatives at zero
also agree, so \(B_{b_1}=B_{b_2}\).
The reconstruction formulas \eqref{eq:fourier-reconstruction} and \eqref{eq:zero-frequency} now give
\begin{equation}
\mathcal F_+b_1(k)=\mathcal F_+b_2(k) \quad\text{for all }k\in\mathbb R^n.
\end{equation} 
Uniqueness of the Fourier transform gives \(b_1=b_2\) almost everywhere in \(\Omega\), and the continuity of $b_1,b_2$ ensures that $b_1=b_2$ in $\Omega$.  \hfill $\square$
\medskip

For the boundary inputs $f=a\varphi$, we have the following corollary.
\begin{corollary}\label{cor:fixed-pulse}
Let $T>0$, and let \(a\) be given in \eqref{eq:fixed-pulse}. If
\begin{equation*}
 \Lambda_{b_1}^T(a\varphi)=\Lambda_{b_2}^T(a\varphi) \quad {\rm in}\,\, C([0,T];H^{1/2}(\Ga)) \quad {\rm for\,\, all }\,\, \varphi\in H^{3/2}(\Ga),
\end{equation*}
then \(b_1=b_2\) in \(\Om\).
\end{corollary}

\begin{proof}
Proposition~\ref{prop:laplace-identification} shows that the
boundary measurements for the Dirichlet data \(f(t,x)=a(t)\varphi(x)\),
with \(\varphi\in H^{3/2}(\Gamma)\), determine \(N_b(s)\) for every \(s\ge0\). The known values of \(N_b(s)\), together with
Lemma~\ref{lem:derivative}, determine \(B_b=N_b'(0)\). The reconstruction formulas
\eqref{eq:fourier-reconstruction} and
\eqref{eq:zero-frequency} determine the Fourier transform of the zero extension of \(b\). Again using the injectivity of the Fourier transform, we have $b_1=b_2$ in $\Omega$.
\end{proof}

\section{Stable determination of the viscosity coefficient}\label{sec:stability}

In this section, we prove Theorem~\ref{thm:stability}.
Throughout, let \(b_1,b_2\in\mathcal B_M\). We first estimate \(\|b_1-b_2\|_{L^2(\Om)}\) in terms of
\(B_{b_1}-B_{b_2}\). Identity~\eqref{eq:difference-moment} expresses \(B_{b_1}-B_{b_2}\) as an integral of the boundary flux difference over  \((0,\infty)\). For measurements on \((0,T)\), we estimate the contribution from \(t>T\) using quantitative continuation and exponential decay.

\subsection{Spatial stability and quantitative continuation from finite-time boundary measurements}

Set \(q=b_1-b_2\), \(B_q=B_{b_1}-B_{b_2}\), and
\begin{equation}
\eta=\|B_q\|_{\mathcal L(H^{3/2}(\Ga),H^{-1/2}(\Ga))}.
\end{equation}
We have the following lemma:

\begin{lemma}\label{lem:spatial-log}
There exists \(C>0\), depending only on \(\Om,n\), and \(M\), such that
\begin{equation}\label{eq:spatial-log}
\|q\|_{L^2(\Om)}\le C\omega_\infty(\eta).
\end{equation}
\end{lemma}

\begin{proof}
Let \(\widetilde q\in L^2(\R^n)\) be the zero extension of \(q\). For \(k\ne0\), the harmonic exponentials in Theorem~\ref{thm:identification} give
\begin{equation}\label{eq:stability-fourier}
\widehat{\widetilde q}(k)=-\frac{2}{|k|^2}\pair{B_q(f_k-1)}{g_k-1},\quad \widehat{\widetilde q}(k)=\int_\Om q(x)e^{ik\cdot x}\dd x.
\end{equation}
Subtracting \(1\) from \(f_k\) and \(g_k\) leaves the gradients
of their harmonic extensions unchanged in \eqref{eq:main-derivative}.
For these modified boundary functions, the trace estimates give
\begin{equation}
\|f_k-1\|_{H^{3/2}(\Ga)}\le C|k|(1+|k|)e^{C|k|},\quad \|g_k-1\|_{H^{1/2}(\Ga)}\le C|k|e^{C|k|}.   
\end{equation}

Substituting these bounds into \eqref{eq:stability-fourier} and using continuity at \(k=0\), we obtain
\begin{equation}\label{eq:stability-fourier-bound}
|\widehat{\widetilde q}(k)|\le C\eta(1+|k|)e^{C|k|},\quad k\in\R^n.
\end{equation}
We choose a bounded extension \(E:H^2(\Om)\to H^2(\R^n)\), and let \(P_K\) be the orthogonal Fourier projection onto \(\{|k|\le K\}\).
Write \(X=\|q\|_{L^2(\Om)}\), and let \(Q>0\) be a fixed upper bound for \(\|q\|_{H^2(\Om)}\).
Since \(Eq=q\) on \(\Om\), Plancherel's identity and \eqref{eq:stability-fourier-bound} yield
\begin{equation}\label{eq:frequency-splitting}
\begin{aligned}
X^2&=(\widetilde q,Eq)_{L^2(\R^n)}=(P_K\widetilde q,Eq)_{L^2(\R^n)}+(\widetilde q,(I-P_K)Eq)_{L^2(\R^n)}\\
&\le CQ\eta e^{cK}+\frac{CQ}{K^2}X,\quad K\ge1.
\end{aligned}
\end{equation}
We estimate the low-frequency term using
\eqref{eq:stability-fourier-bound}. For the high-frequency term, the \(H^2\) bound on \(Eq\) yields the factor \(K^{-2}\). Young's inequality implies
\begin{equation}
X\le C\sqrt{Q\eta}\,e^{\frac{cK}{2}}+\frac{CQ}{K^2}.
\end{equation}
For sufficiently small \(\eta>0\), we can choose 
\(K=c_2L(\eta)\), where \(c_2>0\) is fixed and sufficiently small. The first term is then bounded by \(CK^{-2}\), which proves \eqref{eq:spatial-log}.
For \(\eta=0\), let \(K\to\infty\) in \eqref{eq:frequency-splitting}. For \(\eta\) bounded away from zero, the estimate directly follows from the uniform \(L^2\) bound on \(q\). Hence, the proof is complete.
\end{proof}

For the fixed function \(a\), define
\begin{equation}
\delta_T(b_1,b_2):=\sup_{\|\varphi\|_{H^{3/2}(\Ga)}=1}\sup_{0\le t\le T}\|Y_{b_1}(t,\varphi)-Y_{b_2}(t,\varphi)\|_{H^{-1/2}(\Ga)}.
\end{equation}
The continuous inclusion \(H^{1/2}(\Ga)\hookrightarrow H^{-1/2}(\Ga)\) and the identity
\begin{equation*}
\|a\varphi\|_{\mathcal F_T}=\|a\|_{H^3(0,T)}\|\varphi\|_{H^{3/2}(\Ga)}
\end{equation*}
give
\begin{equation}\label{eq:fixed-full-distance}
\delta_T(b_1,b_2)\le C_a d_T(b_1,b_2).
\end{equation}
Since \(a\) is supported in \((0,\tau)\), the constant \(C_a\) is independent of \(T>\tau\).
To estimate the integral in \eqref{eq:difference-moment}
over \(t>T\), we introduce \(z=t-\tau\) and consider 
$$v(z):=Y_{b_1}(\tau+z,\varphi)-Y_{b_2}(\tau+z,\varphi).$$
We will show that this difference extends holomorphically to the half-plane \(\operatorname{Re}z>0\) and establish
a growth bound.

\begin{lemma}\label{lem:complex-time-bound}
For \(b\in\mathcal B_M\), the semigroup \(S_b\) extends holomorphically to \(\{z\in\mathbb C:\operatorname{Re}z>0\}\) and satisfies
\begin{equation}\label{eq:half-plane-growth}
\|S_b(x+iy)\|_{\mathcal L(\cH)}+\|S_b(x+iy)\|_{\mathcal L(D(\mathcal G_b))}\le2\exp\left(\frac{4y^2}{b_*x}\right),\quad x>0,\quad y\in\R.
\end{equation}
For \(\|\varphi\|_{H^{3/2}(\Ga)}=1\), there exist \(H\ge1\) and \(C,\omega>0\), depending only on \(\Om,n,b_*,b^*,M,a\), and \(\tau\), such that
\begin{equation}\label{eq:half-plane-output}
\|v(x+iy)\|_{H^{-1/2}(\Ga)}\le H\exp\left(\frac{Cy^2}{x}\right),\quad \|v(t)\|_{H^{-1/2}(\Ga)}\le He^{-\omega t},\quad t>0.
\end{equation}
\end{lemma}

\begin{proof}
For \(\lambda>0\), the shifted form \(\boldsymbol a_b^\lambda=\boldsymbol a_b+\lambda(\cdot,\cdot)_{\cH}\), with \(\boldsymbol a_b\) as in Lemma~\ref{lem:semigroup}, satisfies
\begin{equation}
|\operatorname{Im}\boldsymbol a_b^\lambda(X,X)|\le\frac{1}{\sqrt{\lambda b_*}}\operatorname{Re}\boldsymbol a_b^\lambda(X,X).
\end{equation}
For \(x>0\) and \(y\ne0\), choose
\(\lambda=\frac{4y^2}{b_*x^2}\). The previous estimate shows that \(\boldsymbol a_b^\lambda\) is sectorial with angle at most $\theta_\lambda=\arctan(\frac{x}{2|y|}).$
The associated operator \(A_\lambda=\lambda I-\mathcal G_b\) has numerical range in the same sector. Since \(\mathcal G_b\) generates a contraction semigroup, \(1+\lambda\) belongs to its resolvent set. Thus \(-1\) is a resolvent point of \(A_\lambda\) outside this sector.
Since \(|\arg(x+iy)|<\frac{\pi}{2}-\theta_\lambda\),
applying \cite[Theorem~1.54]{Ouhabaz2005} to
\(A_\lambda\), we obtain
\begin{equation}
\|e^{-\lambda(x+iy)}S_b(x+iy)\|_{\mathcal L(\cH)}\le1.
\end{equation}
Since \(S_b(z)\) commutes with \(\mathcal G_b\) on
\(D(\mathcal G_b)\), the same bound holds in the graph norm. For \(y=0\), the estimate follows from contractivity. The extensions obtained for different values of \(\lambda\) coincide with \(S_b(t)\) for \(t>0\), and hence agree on overlapping sectors by uniqueness of holomorphic continuation. As these sectors cover the right half-plane, \eqref{eq:half-plane-growth} holds for all \(z\) with \(\operatorname{Re}z>0\).

Applying Proposition~\ref{prop:wellposed} on the fixed interval \((0,\tau+1)\), we obtain a bound for
\(\|X(\tau)\|_{D(\mathcal G_b)}\) that is uniform for
\(\|\varphi\|_{H^{3/2}(\Ga)}=1\) and independent of \(T\). Combining \eqref{eq:homogeneous-tail} with the bound for \(\mathcal C_b\) in Lemma~\ref{lem:semigroup} and the estimates \eqref{eq:half-plane-growth} and \eqref{eq:exponential-decay} yields \eqref{eq:half-plane-output}.
\end{proof}

\begin{proposition}\label{prop:finite-to-derivative}
Fix \(a\), \(\tau\), and \(h_0>0\), and let \(h=T-\tau\ge h_0\).
For \(b_1,b_2\in\mathcal B_M\), write \(\delta=\delta_T(b_1,b_2)\) and \(\eta=\|B_{b_1}-B_{b_2}\|_{\mathcal L(H^{3/2}(\Ga),H^{-1/2}(\Ga))}\).
There exist \(C,c,\delta_0>0\), depending only on \(\Om,n,b_*,b^*,M,a,\tau\), and \(h_0\), such that
\begin{equation}\label{eq:finite-to-derivative}
\eta\le C\exp\left(-c\min\{L,\sqrt{hL}\}\right),\quad L=L(\delta),\quad 0<\delta<\delta_0.
\end{equation}
The constants are independent of \(T\).
If \(\delta=0\), then \(\eta=0\).
\end{proposition}

\begin{proof}
Fix \(\varphi\) with \(\|\varphi\|_{H^{3/2}(\Ga)}=1\), and let \(v\) be as in Lemma~\ref{lem:complex-time-bound}.
Set \(a_h=\frac{h}{3}\), \(b_h=\frac{2h}{3}\), and let \(J_h=\{t\in\R:a_h\le t\le b_h\}\).
The measured data give \(\|v(t)\|\le\delta\) on \(J_h\).
For \(R\ge2b_h\), consider the disk \(D_R=\{z\in\mathbb C:|z-R|<R\}\), tangent to the imaginary axis at the origin, as illustrated in Figure~\ref{fig:slit-disk}.
For \(z=x+iy\in D_R\), the inequality \(y^2<2Rx-x^2\) and \eqref{eq:half-plane-output} imply \(\|v(z)\|\le H_R:=He^{C_0R}\).

\begin{figure}[!tb]
\centering
\includegraphics[width=0.80\textwidth]{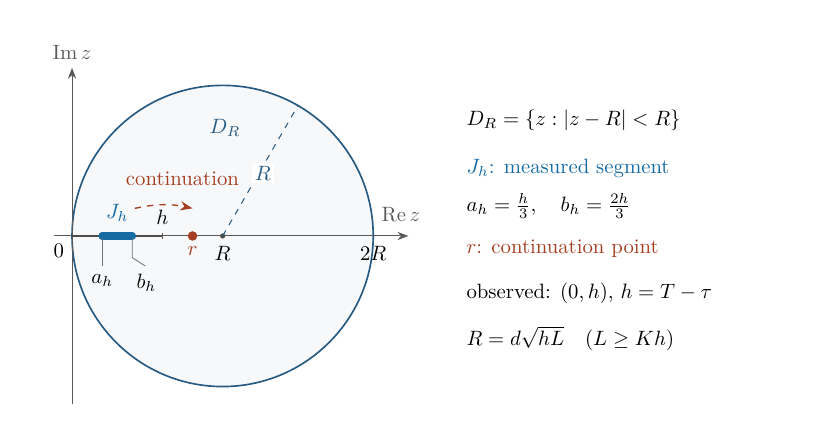}
\caption{Continuation in shifted time \(z=t-\tau\) from the measured segment \(J_h\subset D_R\) to real points \(b_h\le r\le R\).}
\label{fig:slit-disk}
\end{figure}

Define the Green potential
\begin{equation}\label{eq:disk-green-potential}
g_R(z)=\int_{a_h}^{b_h}\log\Big|\frac{z+s-\frac{zs}{R}}{z-s}\Big|\dd s.
\end{equation}
The integrand in \eqref{eq:disk-green-potential} is the Green function of \(D_R\) with pole at \(s\), and its logarithmic singularity is integrable.
Thus \(g_R\) is positive and harmonic on \(D_R\setminus J_h\), vanishes on the circle, and extends continuously to \(J_h\).
For \(t\in J_h\), comparison with \(\log\left(\frac{t+s}{|t-s|}\right)\) and the scaling \(t=ht'\), \(s=hs'\) give \(g_R(t)\le M_0h\), where \(M_0\) is independent of \(h\) and \(R\). For \(b_h<r\le R\) and \(a_h\le s\le b_h\), we have
\begin{equation}
\log\Big(\frac{r+s-\frac{rs}{R}}{r-s}\Big)\ge\log\Big(\frac{r}{r-s}\Big)\ge\frac{s}{r}.
\end{equation}
Integrating over \(s\in[a_h,b_h]\) and extending the estimate to \(r=b_h\) by continuity, we obtain
\[
g_R(r)\ge\frac{h^2}{6r},\quad b_h\le r\le R.
\]

Let \(\ell\) be a bounded linear functional on \(H^{-1/2}(\Ga)\) with \(\|\ell\|=1\). The subharmonic function
\begin{equation}
\log\left(\frac{|\ell(v(z))|}{H_R}\right)+\log\left(\frac{H_R}{\delta}\right)\frac{g_R(z)}{M_0h}
\end{equation}
has nonpositive boundary upper limits on both the slit and the circle. At the tangent point \(z=0\), the bound by \(H_R\) gives the required upper limit without extending \(v\) across the imaginary axis. Applying the maximum principle for subharmonic functions
\cite[Theorem~2.3.1(b)]{Ransford1995} and taking the supremum over \(\ell\), we obtain
\begin{equation}\label{eq:disk-continuation}
\|v(r)\|\le H\exp\Big(C_0R-\frac{chL}{R}\Big),\quad b_h\le r\le R.
\end{equation}
Here we have used \(g_R(r)\ge\frac{h^2}{6R}\) and \(\log\left(\frac{H}{\delta}\right)=L+O(1)\) for sufficiently small \(\delta>0\).

Choose \(d>0\) sufficiently small and then \(K\ge1\) sufficiently large that \(d\sqrt{K}\ge\frac{4}{3}\).
First suppose \(L\ge Kh\), and set \(R=d\sqrt{hL}\).
This choice gives \(R\ge2b_h\) and makes the exponent in \eqref{eq:disk-continuation} at most \(-c_1\sqrt{hL}\).
We split the integral into three parts over
\((0,\tau+b_h)\), \((\tau+b_h,\tau+R)\), and
\((\tau+R,\infty)\).
We estimate these parts using the measured data,
\eqref{eq:disk-continuation}, and the exponential decay in \eqref{eq:half-plane-output}, respectively, and obtain
\begin{equation}
\begin{aligned}
\int_0^\infty
t\|Y_{b_1}(t,\varphi)-Y_{b_2}(t,\varphi)\|\dd t\le C(1+h)^2\delta
+C(1+R)^2e^{-c_1\sqrt{hL}}
+C(1+R)e^{-\omega R}.
\end{aligned}
\end{equation}
Using \(h_0\le h\le\frac{L}{K}\) and \(R=d\sqrt{hL}\), the polynomial factors can be absorbed into a smaller exponential rate, uniformly in \(h\).
By \eqref{eq:difference-moment} and taking the supremum
over all \(\varphi\) with \(\|\varphi\|_{H^{3/2}(\Ga)}=1\), we obtain \(\eta\le Ce^{-c\sqrt{hL}}\).

If \(L<Kh\), set \(r_0=\frac{L}{2K}<\frac{h}{2}\).
Since \(\tau+r_0<T\), the boundary measurements control
the integral in \eqref{eq:difference-moment} over
\((0,\tau+r_0)\). Estimating the remaining integral using the exponential decay in \eqref{eq:half-plane-output}, we obtain
\begin{equation}
\eta\le C(1+r_0)^2\delta+C(1+r_0)e^{-\omega r_0}
\le Ce^{-cL}.
\end{equation}
The two cases prove \eqref{eq:finite-to-derivative}.
If \(\delta=0\), then \(Y_{b_1}(t,\varphi)=Y_{b_2}(t,\varphi)\) for \(0<t<T\). By the identity theorem for real-analytic functions, this equality holds for all \(t>\tau\). Equation~\eqref{eq:difference-moment} then gives \(\eta=0\). Thus, we finish the proof.
\end{proof}

\subsection{Proof of Theorem~\ref{thm:stability}}

\begin{proof}
For the weighted infinite-time data, by the identity \eqref{eq:difference-moment}, we can derive
\begin{equation}\label{eq:moment-Lipschitz}
\eta\le\frac{1}{A_0}\delta_\infty(b_1,b_2).
\end{equation}
Hence \eqref{eq:infinite-single-log} follows from combining \eqref{eq:moment-Lipschitz} with Lemma~\ref{lem:spatial-log}.

For finite-time measurements, fix \(h_0>0\) and assume
\(h=T-\tau\ge h_0\). If \(\delta_T(b_1,b_2)>0\) is sufficiently small, set 
\(L=L\bigl(\delta_T(b_1,b_2)\bigr)\).
Combining Proposition~\ref{prop:finite-to-derivative}
with Lemma~\ref{lem:spatial-log}, we obtain
\begin{equation}\label{eq:finite-delta-estimate}
\|b_1-b_2\|_{L^2(\Om)}
\le\frac{C}{\min\{L,\sqrt{hL}\}^2}
=\frac{C}{L\min\{L,h\}}.
\end{equation}
If \(\delta_T(b_1,b_2)\) is bounded away from zero, then \(L\) is bounded. Since \(L\min\{L,h\}\le L^2\), the uniform \(L^2(\Om)\) bound on \(b_1-b_2\) gives the same estimate after increasing \(C\).
The constant \(C\) is independent of \(T\) for \(h\ge h_0\). Set \(A=\max\{1,C_a\}\) and 
\(L_T=L\bigl(d_T(b_1,b_2)\bigr)\). By \eqref{eq:fixed-full-distance},
\[
L\ge\frac{L_T}{A},\quad \min\{L,h\}\ge\frac1A\min\{L_T,h\}.
\]
Combining these inequalities with \eqref{eq:finite-delta-estimate}, we obtain \eqref{eq:finite-observation-time}. For each fixed \(T>\tau\), we have
\[
\min\{L_T,T-\tau\}\ge\min\{\log3,T-\tau\}>0.
\]
Using this lower bound in \eqref{eq:finite-observation-time} gives \eqref{eq:finite-single-log}.

Finally, if \(\delta_T(b_1,b_2)=0\), Proposition~\ref{prop:finite-to-derivative} gives \(\eta=0\), and Lemma~\ref{lem:spatial-log} implies \(b_1=b_2\) in \(\Om\). Therefore the proof of Theorem~\ref{thm:stability} is finished.
\end{proof}

\section{Numerical experiments}\label{numerical}

We reconstruct \(b=1+q\) on the unit disk from time-dependent boundary reactions, using \(b_0=1\) as the known reference.
The boundary reactions are the components of the finite-element residual corresponding to the boundary degrees of freedom and represent the total-flux measurements.
For the regularized Fourier inversion, we use polar frequency sampling and Tikhonov or total variation penalties, as in the numerical study of the semilinear Schr\"odinger equation in \cite{ElMaddahLassasTyni2026}.
We form differential reactions, compute their centered time moments, convert the moments into Fourier data, and recover the coefficient by regularization.

\subsection{From boundary reactions to Fourier data}

For the input \(a(t)\varphi\), write \(\Delta Y(t,\varphi)=Y_b(t,\varphi)-Y_{b_0}(t,\varphi)\) and \(B_q=B_b-B_{b_0}\).
We call the target-minus-reference boundary reaction the differential reaction.
Evaluating \eqref{eq:laplace-transfer} at \(s=0\) gives \(\int_0^\infty\Delta Y(t,\varphi)\dd t=0\) because \(N_b(0)=N_{b_0}(0)\).
Consequently, \eqref{eq:difference-moment} yields
\begin{equation}\label{eq:num-centered-moment}
B_q\varphi=-\frac{1}{A_0}\int_0^\infty(t-c)\Delta Y(t,\varphi)\dd t
\end{equation}
for every \(c\in\R\).
Let \(t_j\) be the sampling times up to \(T\) and let \(\omega_j\) be the trapezoidal weights.
We approximate \eqref{eq:num-centered-moment} by the weighted sum of the sampled differential reactions with weights
\begin{equation}\label{eq:num-time-weights}
w_j=-\frac{\omega_j(t_j-c_T)}{A_0},\quad c_T=\frac{\sum_j\omega_j^2t_j}{\sum_j\omega_j^2}=\frac{T}{2},
\end{equation}
where the last equality holds on the uniform grid used here.
For independent time samples of equal noise variance, this shift minimizes \(\sum_jw_j^2\) over constant shifts.
Truncation at \(T\) leaves a tail integral in addition to the quadrature and measurement errors.

On the disk, put \(z=x_1+ix_2\) and choose the boundary functions \(\varphi_m=\bar z^m|_\Ga\) for \(1\le m\le M_{\rm ang}\), each implemented by real cosine and sine inputs.
Here \(M_{\rm ang}\) is the number of retained angular modes.
Since their harmonic extensions are \(\bar z^m\), \eqref{eq:main-derivative} gives
\begin{equation}\label{eq:num-harmonic-moments}
d_{nm}=\frac{\pair{B_q\varphi_m}{\varphi_n}}{2nm}=\int_\Om q(x)z^{n-1}\bar z^{m-1}\dd x,\quad 1\le n,m\le M_{\rm ang}.
\end{equation}
We form the pairings from the time-weighted reactions and use \(d_{nm}=\overline{d_{mn}}\) to average reciprocal entries with inverse-variance weights.
For independent boundary noise of equal variance within each input pair, angular orthogonality on the equispaced grid gives diagonal noise covariance for the real diagonal entries and the real and imaginary parts of the strictly upper triangular entries.
Let \(d^\rho\) be this real vector of measured moments and let \(S\) be the diagonal matrix of their standard deviations per unit relative noise \(\rho\).
Thus the moment-noise covariance is \(\rho^2S^2\); the calibration matrix \(S\) is independent of the noise level and remains fixed when \(\rho=0\).
The variances in \(S\) follow by propagating the reaction noise through \eqref{eq:num-time-weights}, the boundary pairings and the reciprocal averages.

For \(k=(k_1,k_2)\), set \(\gamma_\pm=\frac{ik_1\mp k_2}{2}\).
Expanding the factors in \(e^{ik\cdot x}=e^{\gamma_-z}e^{\gamma_+\bar z}\) gives the truncated Fourier representation
\begin{equation}\label{eq:num-fourier-contraction}
(P_{M_{\rm ang}} d)(k)=\sum_{n,m=1}^{M_{\rm ang}}\frac{\gamma_-^{n-1}\gamma_+^{m-1}}{(n-1)!(m-1)!}\,d_{nm}.
\end{equation}
At \(k=0\), this expression gives the zeroth contrast moment \(d_{11}=\int_\Om q(x)\dd x\).
The same moment-to-Fourier transformation is applied to the measurements and the discrete model.

\subsection{Regularized reconstruction}

We approximate \(q\) by constants \(u_\ell\) on the intersections \(C_\ell\) of a Cartesian grid with the disk.
The matrix \(A\) integrates the real moment kernels in \eqref{eq:num-harmonic-moments} over these cells, using tensor Gauss quadrature on interior cells and subcell quadrature on cells cut by the boundary.
The Fourier samples generated by \eqref{eq:num-fourier-contraction} share the same moment data and hence have correlated errors.
Let \(\mathcal P\) be the matrix formed from the real and imaginary rows of \(P_{M_{\rm ang}}\) in the real moment coordinates.
We scale the nonzero rows of \(\mathcal P S\) to unit norm and let \(V_r\) be the matrix whose columns are the right singular vectors with singular values exceeding a prescribed fraction of the largest one, where \(r\) is the number of retained directions.
Dividing the corresponding left singular coordinates by their singular values gives the covariance-weighted fit \(Qu\simeq y\), where
\begin{equation}
Q=V_r^\top S^{-1}A,\quad y=V_r^\top S^{-1}d^\rho.
\end{equation}

For the Tikhonov reconstruction, let \(D\) be the matrix of horizontal and vertical pixel differences, \(G=D^\top D\), \(H=\operatorname{diag}(|C_\ell|)\), and \(h\) the grid spacing.
Let \(\ell_{\rm reg}>0\) be the regularization length scale that controls the relative weights of the first- and second-difference penalties.
We minimize
\begin{equation}
\|Qu-y\|_2^2+\alpha\left(\|H^{1/2}u\|_2^2+\ell_{\rm reg}^2\|Du\|_2^2+\frac{\ell_{\rm reg}^4}{h^2}\|Gu\|_2^2\right)
\end{equation}
and project the result onto \(0\le u_\ell\le1.5\).
The unconstrained Tikhonov solution is \(L_\alpha y\), where
\begin{equation}
L_\alpha=(Q^\top Q+\alpha R_{\rm reg})^{-1}Q^\top,\quad R_{\rm reg}=H+\ell_{\rm reg}^2G+\frac{\ell_{\rm reg}^4}{h^2}G^2.
\end{equation}
We select \(\alpha\) by generalized cross-validation, minimizing
\begin{equation}
\frac{\|(I_r-QL_\alpha)y\|_2^2}{\bigl(r-\operatorname{tr}(QL_\alpha)\bigr)^2},
\end{equation}
where \(I_r\) is the \(r\times r\) identity matrix and \(\operatorname{tr}\) denotes the matrix trace.
We use 210 logarithmically spaced values from \(10^{-13}\alpha_{\max}\) to \(\alpha_{\max}\), where \(\alpha_{\max}\) is the largest eigenvalue of \(QR_{\rm reg}^{-1}Q^\top\).
We restrict the candidates to those for which the predicted area-weighted root-mean-square perturbation of the unconstrained reconstruction is at most \(0.022\).
For a fixed \(\alpha\), this prediction is \(\sqrt{\rho^2+\rho_{\rm mod}^2}\,\frac{\|H^{1/2}L_\alpha\|_F}{\sqrt{\operatorname{tr}H}}\), where \(\|\cdot\|_F\) denotes the Frobenius norm.
If no candidate satisfies this cap, we use \(\alpha_{\max}\).
The prescribed floor \(\rho_{\rm mod}\) allows for unresolved numerical errors in the parameter-selection rule.
This linear noise-propagation indicator is evaluated before projection and does not bound the final relative reconstruction error.

For the total variation (TV) reconstruction, we use the anisotropic discrete penalty \(\|Du\|_1\), the sum of the absolute horizontal and vertical pixel differences, and minimize
\begin{equation}\label{eq:num-tv}
\frac12\|Qu-y\|_2^2+\lambda_{\rm TV}\|Du\|_1,\quad 0\le u_\ell\le1.5.
\end{equation}
We solve \eqref{eq:num-tv} by the alternating direction method of multipliers, initialized by the projected Tikhonov solution \(u_{\rm Tik}\).
The weight is \(\lambda_{\rm TV}=\frac{0.25\varepsilon^2}{\max\{\|Du_{\rm Tik}\|_1,10\}}\), where \(\varepsilon=1.05\sqrt r\sqrt{\rho^2+\rho_{\rm mod}^2}\).

\subsection{Experimental setup and results}

For \(0\le s<d\), let \(\chi_d(s)=\exp\bigl(1-\frac{1}{1-(\frac{s}{d})^2}\bigr)\), extended by zero for \(s\ge d\).
The off-center bump is \(\chi_{0.4}(|x-c_1|)\) with \(c_1=(0.2,0.4)\), and the two-bump contrast adds \(\frac{1}{2}\chi_{0.4}(|x-c_2|)\) with \(c_2=(-0.4,-0.4)\).
For the other two contrasts, we convolve the indicators of the annulus \(0.3<|x|<0.5\) and the five-lobed region \(0\le r<0.5+0.2\cos(5\theta)\) with the Gaussian \(G_\sigma(x)=\frac{1}{2\pi\sigma^2}\exp(-\frac{|x|^2}{2\sigma^2})\) on \(\R^2\), then restrict the result to \(\Om\).
We use \(\sigma=0.04\) for the annulus and \(\sigma=0.08\) for the five-lobed region.
We evaluate the convolutions using the fast Fourier transform on a padded \(2048\times2048\) grid and use the resulting contrasts both in the forward solves and as the targets for error evaluation.
We use Tikhonov regularization for the off-center and two-bump contrasts and TV for the smoothed annulus and five-lobed contrast.

We solve \eqref{eq:ibvp} for the target and reference separately with quadratic isoparametric finite elements in space and the average-acceleration Newmark method \cite{Newmark1959} in time, with \(\gamma=1/2\) and \(\beta=1/4\).
The measurements are the components of \(M_h\partial_t^2 U+C_h(b)\partial_t U+K_hU\) corresponding to the boundary degrees of freedom, where \(M_h\), \(C_h(b)\) and \(K_h\) are the mass, damping and elastic stiffness matrices, respectively.
Each calculation uses 504 equispaced boundary nodes and \(M_{\rm ang}=20\) pairs of real angular inputs, with time step \(0.0125\) and \(T=22\).
The time-dependent function is \(a(t)=\sin^4\left(\frac{\pi t}{6}\right)\) for \(0<t<6\) and zero elsewhere, with area \(A_0=\frac{9}{4}\).
The moment identity in Proposition~\ref{prop:moment-identity} also holds for this compactly supported \(H^3\) function.
The inversion uses an independent \(88\times88\) Cartesian grid and \(\ell_{\rm reg}=0.14\).
We sample the Fourier half-plane at radii \(\frac{10j}{24}\), \(1\le j\le24\), and angles \(\frac{\pi l}{32}\), \(0\le l<32\), together with the zero frequency.
Since the contrast is real, the remaining frequencies are determined by conjugate symmetry.
The relative singular-value threshold \(3\times10^{-4}\) retains 91 directions for each differential-reaction experiment.

We consider noise-free data and \(3\%\) additive Gaussian noise.
In the noisy experiment, if \(R_\Delta\) is the array of target-minus-reference reactions and \(N_{\rm obs}\) is its number of real entries, the variance per entry is \(\frac{\rho^2\|R_\Delta\|_F^2}{N_{\rm obs}}\), with \(\rho=0.03\).
This calibration fixes the expected squared relative noise norm; the norm ratio of an individual realization may vary.
The entries are perturbed independently before time integration, and the regularization uses \(\rho_{\rm mod}=0.01\).
We perform 64 noise realizations for each bump contrast and 16 for each smoothed inclusion.

\begin{figure}[!t]
\centering
\includegraphics[width=.83\textwidth]{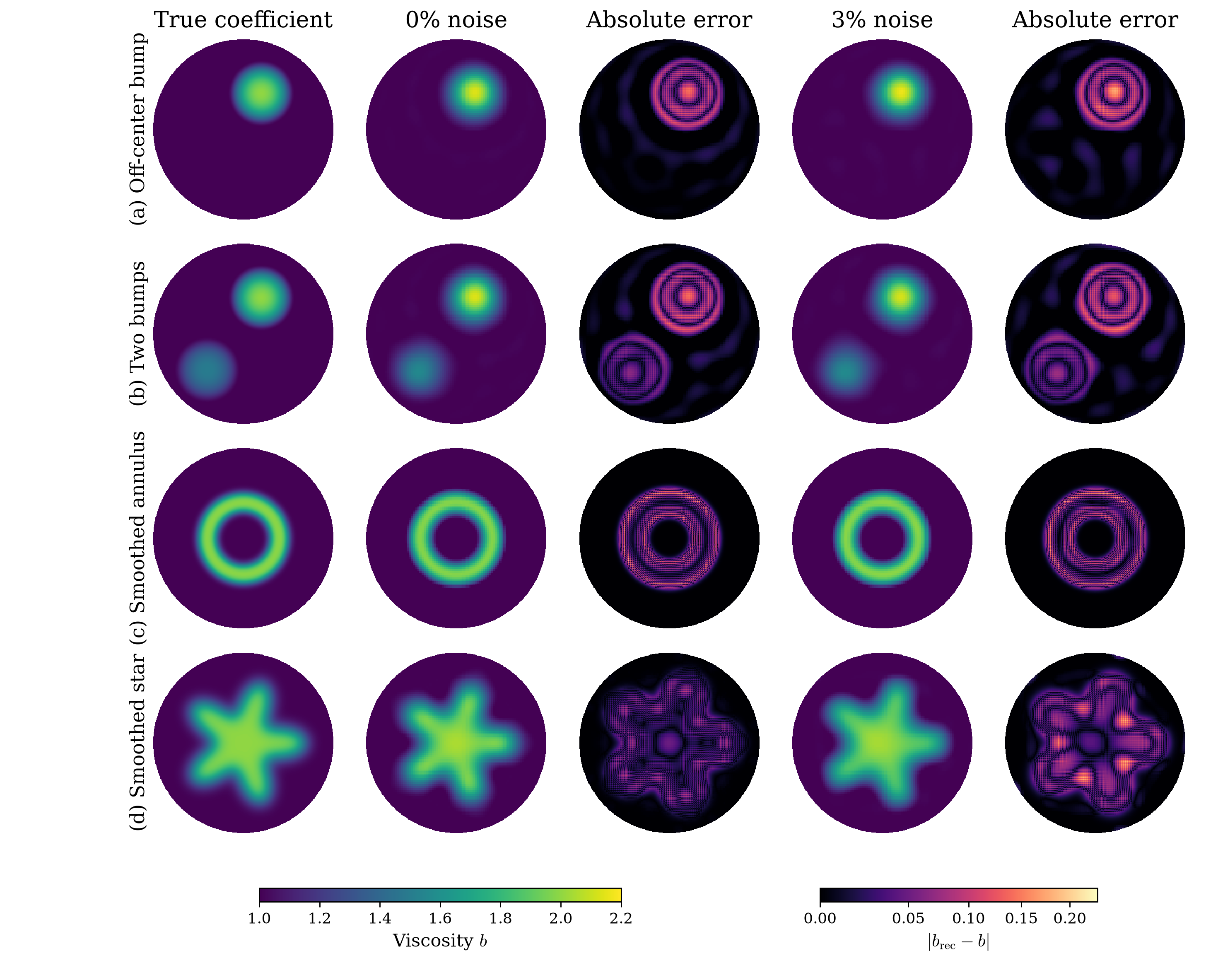}
\caption{True coefficients, noise-free reconstructions and reconstructions with \(3\%\) differential-reaction noise.
Each reconstruction is followed by its pointwise absolute error.
Rows (a)--(d) correspond to the off-center bump, two bumps, smoothed annulus and smoothed star, respectively.
Tikhonov regularization is used in rows (a) and (b) and TV regularization in rows (c) and (d).}
\label{fig:num-four-coefficients}
\end{figure}

We report the relative \(L^2(\Om)\) error
\begin{equation}
E_b=\frac{\|b_{\rm rec}-b\|_{L^2(\Om)}}{\|b\|_{L^2(\Om)}}.
\end{equation}
The norm is evaluated by an independent disk quadrature.
Figure~\ref{fig:num-four-coefficients} shows the noise-free reconstructions and a fixed realization of \(3\%\) differential-reaction noise for each coefficient.
The reconstructions resolve the two separate bumps, the hole in the annulus, and the five lobes of the smoothed star.
As shown in Table~\ref{tab:num-four-coefficients}, the largest \(E_b\) over the differential-noise runs is \(3.29\%\).

\begin{table}[!htbp]
\centering
\caption{Relative errors in percent for the four coefficients.
The noise level is calibrated to the differential reaction.}
\label{tab:num-four-coefficients}
\small
\setlength{\tabcolsep}{4pt}
\begin{tabular}{llrrr}
\toprule
& & \(0\%\) noise & \multicolumn{2}{c}{\(3\%\) differential noise}\\
\cmidrule(lr){4-5}
Coefficient & Method & \(E_b\) & Med.\ \(E_b\) & Max.\ \(E_b\)\\
\midrule
Off-center bump & Tikhonov & 2.50 & 2.71 & 3.10\\
Two bumps       & Tikhonov & 2.72 & 2.91 & 3.29\\
Smoothed annulus & TV & 2.39 & 2.44 & 2.51\\
Smoothed star    & TV & 1.64 & 2.49 & 2.76\\
\bottomrule
\end{tabular}
\end{table}

\begin{figure}[!htb]
\centering
\includegraphics[width=\textwidth]{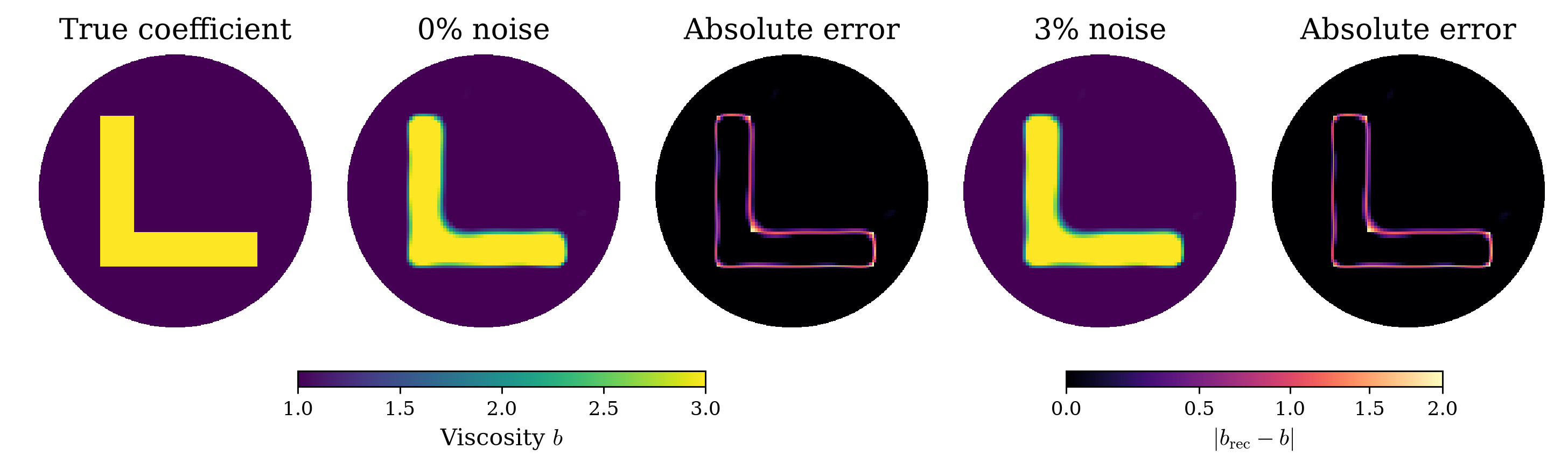}
\caption{TV reconstruction of the discontinuous L-shaped coefficient from noise-free and \(3\%\) differential-reaction data.
The L-shaped region has value \(b=3\), while the surrounding background has value \(b=1\).
The five panels show the true coefficient, the noise-free reconstruction and its pointwise absolute error, and the selected noisy reconstruction and its pointwise absolute error.}
\label{fig:num-l-shape}
\end{figure}

{\interlinepenalty=10000
To test a discontinuous coefficient, let \(L\) be the union of the vertical strip \(-0.55<x<-0.30\), \(-0.55<y<0.55\) and the horizontal strip \(-0.55<x<0.60\), \(-0.55<y<-0.30\), and set \(b=1+2\mathbf{1}_L\).
For this test, we increase the upper pixel bound from \(1.5\) to \(2\) and retain the other reconstruction and differential-reaction noise settings.
Figure~\ref{fig:num-l-shape} shows the noise-free TV result and a \(3\%\) noise realization with seed \(880103\), chosen from 16 draws because its error exceeds the noise-free error.
The displayed errors \(E_b\) are \(11.79\%\) and \(11.84\%\), respectively, while the median over all 16 noisy runs is \(11.74\%\).
The L-shaped inclusion is recovered, but the largest pointwise errors occur near its jump interface.
With \(M_{\rm ang}=20\) and \(\lvert k\rvert\le10\), the Fourier fit leaves more unresolved high-frequency content for this jump coefficient than for the smooth coefficients in Figure~\ref{fig:num-four-coefficients}, consistent with its larger relative error even without noise.\par}

\par
\begingroup
\dimen0=\pagegoal
\advance\dimen0 by -\pagetotal
\ifdim\dimen0<12\baselineskip
\newpage
\fi
\endgroup
\appendix
\section{Uniqueness from a single boundary measurement}\label{sec:single-measurement}
 Helin et al. \cite{HelinLassasYlinenZhang2020} used local observations of the diffusion solution for a single prescribed interior source to determine a closed Riemannian manifold up to isometry. Li and Zhang \cite{LiZhang2024} obtained a single-measurement uniqueness result for a strongly damped wave equation on a compact manifold with boundary, using a single Dirichlet input and partial Neumann data. Their result assumes that the input and output boundary sets intersect and that the metrics agree on the boundary. Following \cite{HelinLassasYlinenZhang2020,LiZhang2024}, we place different spatial boundary functions in successive time intervals to construct a boundary input that yields uniqueness from a single boundary measurement.

\begin{corollary}\label{cor:single-measurement}
For any \(T>0\), there exists a real-valued boundary input
\(F_\star\in\mathcal F_T\), depending only on \(\Om\) and \(T\),
with \(F_\star=0\) on \((T/2,T)\), such that the map
$\mathcal B\ni b\mapsto \Lambda_b^T F_\star$
is injective.
\end{corollary}

\begin{proof}
We choose nonzero functions
\(\phi_j\in C^\infty(\Ga;\mathbb R)\), \(j\ge1\),
such that
\begin{equation}
\overline{\operatorname{span}_{\mathbb R}\{\phi_j:j\ge1\}}^{\,H^{1/2}(\Ga)}=H^{1/2}(\Ga;\mathbb R).
\end{equation} 
Let \(0\le\eta\in C_c^\infty((1/4,1/2);\mathbb R)\) be nonzero, and set
\begin{equation}
r_0=0,\quad r_j=\frac{T}{2}(1-2^{-j}),\quad d_j=r_j-r_{j-1},\quad s_j=r_{j-1}+\frac{d_j}{2}.
\end{equation}
Define
\begin{equation}
C_j^2=\sum_{m=0}^3 d_j^{\,1-2m}\|\partial_t^m\eta\|_{L^2(\mathbb R)}^2,\quad\varepsilon_j=\frac{2^{-j}} {(1+\|\phi_j\|_{H^{3/2}(\Ga)})C_j},
\end{equation}
and
\begin{equation}
a_j(t)=\varepsilon_j\eta \big(\frac{t-r_{j-1}}{d_j}\big),\quad F_j(t,x)=a_j(t)\phi_j(x), \quad F_\star=\sum_{j=1}^{\infty}F_j.
\end{equation}
A direct scaling calculation yields
\begin{equation}
\|F_j\|_{H^3((0,T);H^{3/2}(\Ga))}\le 2^{-j}.
\end{equation}
This implies that \(\sum_{j=1}^{\infty}\|F_j\|_{\mathcal F_T}<\infty\). Thus the series \(\sum_{j=1}^{\infty}F_j\) converges in
\(\mathcal F_T\) to \(F_\star\). Its sum is real-valued, has the required zero initial traces, and vanishes on \((T/2,T)\).

Fix \(b\in\mathcal B\). For each \(j\ge1\), let \(Z_j:=\mathcal R_b(F_j)\) denote the total boundary flux
corresponding to the boundary input \(F_j\). Since \(\Lambda_b^T\) is bounded and linear and \(F_\star=\sum_{j=1}^{\infty}F_j\) in \(\mathcal F_T\), we obtain
\begin{equation}
\sum_{j=1}^{\infty} Z_j|_{[0,T]}
=\Lambda_b^T F_\star
\quad\text{in } C([0,T];H^{1/2}(\Ga)).
\end{equation} 
For \(i>j\), the input \(F_i\) vanishes on \((0,r_j)\). Uniqueness in Proposition~\ref{prop:wellposed} therefore gives \(Z_i=0\) on this interval. By linearity, we have
\begin{equation}
Z_j(t)
=\Lambda_b^T F_\star(t)-\sum_{i<j}Z_i(t),
\quad 0<t<r_j.
\label{eq:single-pulse-decoding}
\end{equation}
Suppose inductively that \(Z_1,\ldots,Z_{j-1}\) have been determined. Equation~\eqref{eq:single-pulse-decoding} then
determines \(Z_j\) on \((0,r_j)\). Since \(F_j=0\) after \(s_j\), Lemma~\ref{lem:tail} shows that \(Z_j\) is analytic
on \((s_j,\infty)\).
Induction from \(j=1\) therefore determines \(Z_j\) on \((0,\infty)\) for every \(j\ge1\).

For each \(j\), let
\begin{equation}
A_{0,j}=\int_0^\infty a_j(t)\,\mathrm dt>0,\quad A_{1,j}=\int_0^\infty t a_j(t)\,\mathrm dt.
\end{equation}
The argument of Proposition~\ref{prop:moment-identity},
applied to \(a_j\), gives
\begin{equation}
B_b\phi_j
=-\frac{1}{A_{0,j}}\int_0^\infty tZ_j(t)\,\mathrm dt
+\frac{A_{1,j}}{A_{0,j}^2}
 \int_0^\infty Z_j(t)\,\mathrm dt.
\end{equation}
Lemma~\ref{lem:tail} ensures that both integrals converge as \(H^{-1/2}(\Ga)\)-valued Bochner integrals. Thus
\(\Lambda_b^T F_\star\) determines \(B_b\phi_j\) for every \(j\). Recalling that the real span of \(\{\phi_j\}_{j\ge1}\)
is dense in \(H^{1/2}(\Ga;\mathbb R)\) and \(B_b\) is bounded, the values \(\{B_b\phi_j\}_{j\ge1}\) uniquely determine
the restriction of \(B_b\) to \(H^{1/2}(\Ga;\mathbb R)\). As \(B_b\) is complex-linear, this restriction determines \(B_b\) on \(H^{1/2}(\Ga)\). The reconstruction formulas \eqref{eq:fourier-reconstruction}
and \eqref{eq:zero-frequency} then determine \(b\).
\end{proof}

\begin{remark}
The unique determination procedure requires analytic continuation from intervals of vanishing length and involves the factors
\(A_{0,j}^{-1}\), where \(A_{0,j}\to0\). The proof therefore does not yield a uniform stability estimate for this
single-input measurement.
\end{remark}

\subsection*{Acknowledgements}
S. Fu is supported by the  Fundamental Research Funds for the Central Universities, NPU, under grant number D5000250416, the Natural Science Basic Research Program of Shaanxi under grant number 2026JC-YBQN-0003, and the key program of the National Natural Science Foundation of China under grant number 62433020.
X. Xu is partially supported by the National Key Research and Development Program of China (No. 2024YFA1012303), Fundamental and Interdisciplinary Disciplines Breakthrough Plan of the Ministry of Education of China (JYB2025XDXM805), National Natural Science Foundation of China (No. 12525112), and Zhejiang Key Laboratory of Airspace Awareness and Autonomous Unmanned Systems.

\subsection*{Conflict of Interest Statement}
The authors declare that they have no conflict of interest.

\subsection*{Data Availability Statement}
The numerical experiments use synthetic data generated using the models and parameters described in this article. The data supporting the numerical results are available from the corresponding author upon reasonable request.

\bibliographystyle{abbrv}
\bibliography{references}
\end{document}